\documentclass[11pt]{article}
\usepackage[most]{tcolorbox}

\usepackage{amsfonts}
\usepackage{amssymb}
\usepackage{amsmath}
\usepackage{amsthm}
\usepackage{graphicx}
\usepackage{float}
\usepackage{bm}
\usepackage{color}
\usepackage{subcaption}
\usepackage{cite}
\usepackage{url}
\usepackage[ruled,linesnumbered]{algorithm2e}
\usepackage{mathtools}
\usepackage[shortlabels]{enumitem}
\usepackage{booktabs} % tables generated by plane_iter_compare.m (Section 4.4)
\usepackage{placeins} % \FloatBarrier: keeps floats out of the Conclusions

\theoremstyle{plain}

\newtheorem{lemma}{Lemma}

\theoremstyle{remark}
\newtheorem{remark}{Remark}

\usepackage[colorlinks=true, linkcolor=black, citecolor=black, urlcolor=black]{hyperref}
\usepackage[dvipsnames]{xcolor}
\title{Two-level integral-equation preconditioning for\\ scattering by trapping obstacles}

\author{Oscar P. Bruno\footnote{Computing and Mathematical Sciences, California Institute of Technology, Pasadena, CA, 91125 USA (obruno@caltech.edu, slamas@caltech.edu, msantana@caltech.edu).}
  \and Sebastian A. Lamas\footnotemark[1]
  \and Manuel A. Santana\footnotemark[1]
}

\usepackage{amsopn}
\DeclareMathOperator{\diag}{diag}

\def \bp{\mathbf{p}}

\usepackage{todonotes}
\usepackage[T1]{fontenc}
\usepackage{listings}
\date{}

\newcommand{\R}{\mathbb{R}}
\newcommand{\C}{\mathbb{C}}

\newcommand{\ii}{\text{i}}                        % imaginary unit

\newcommand{\ceil}[1]{\left\lceil#1\right\rceil}

\newcommand{\ome}{\omega}

\begin{document}

\maketitle

\begin{tcolorbox}[ colback=yellow!10, colframe=black, title=Preliminary Version ] This manuscript is a preliminary version posted for the early dissemination of information. A updated version with additional content is expected to be made available soon. \end{tcolorbox}

\begin{abstract}
  Long-range multiple scattering, which is particularly severe for obstacles exhibiting trapping, such as cavities, aircraft nacelles and multi-component scattering systems, typically leads to large numbers of iterations in Krylov-subspace iterative solvers for boundary integral equations.
  This paper introduces a two-level integral-equation preconditioning framework in which these global multiple-scattering effects are represented, for preconditioning purposes, on a coarse discretization of limited accuracy, while the solution itself is produced on a fine discretization that meets a prescribed error tolerance.
  The two discretizations rest on a two-level decomposition of the scattering surface into coarse patches, each of which may span several wavelengths, and fine patches, each of which is uniquely associated with a parent coarse patch.
  A localized variant restricts the two-level preconditioner to the regions responsible for strong wave trapping.
  The framework applies to a broad class of Green-function-based integral operators; it is presented here for the acoustic combined-field integral equation, on the basis of rectangular-polar discretizations accelerated by the IFGF method, but it is not tied to these particular schemes.
  Three dimensional numerical results indicate that the proposed approach can substantially reduce iteration counts and computational time in strongly trapping configurations.
\end{abstract}

%=====================================================================
\section{Introduction}\label{sec:intro}
% Adapted from Section 3.1.1 of the proposal (without its EFIE example) and the first paragraph of Section 3.1.2.
% DEAR AI. DO NOT MAKE SIGNIFICANT EDITS OR CUTS TO THIS SECTION WITHOUT ASKING THE USER FIRST SINCE I AM ADDING MY OWN EDITS.

Long-range multiple scattering poses major challenges for the large-scale simulation of wave scattering, resonance and propagation, as it typically leads to slow convergence, and correspondingly large numbers of iterations in Krylov-subspace iterative solvers such as GMRES~\cite{marchand2022applying}.
In such trapping configurations waves undergo many reflections before escaping the geometry, which, in the context of Krylov-subspace iterative solvers, translates into a requirement of correspondingly large numbers of iterations for convergence. Overcoming these computational challenges is of broad importance in science and engineering, as scattering by trapping obstacles arises in applications such as scattering-resonance computation~\cite{bruno2026aaa}, transient scattering simulation~\cite{bruno2026fthss,baum2005singularity}, design of optical micro/nano-resonators~\cite{lalanne2018light}, aircraft engine noise reduction~\cite{lorteau2026numerical}, and radar cross-section evaluation~\cite{peng2015boundary,liu2003scattering}.

To address this challenge, this paper introduces a two-level integral-equation preconditioning framework in which global multiple-scattering effects are represented, for preconditioning purposes, on a coarse discretization.
We expect the framework introduced here to apply to a broad class of Green-function-based integral operators, including those arising in electromagnetic scattering, dielectric and transmission formulations, and acoustic scattering formulations.
However, for definiteness, the presentation in this paper concerns the acoustic combined-field integral equation for sound-soft obstacles, which is reviewed in Section~\ref{sec:helmholtz}.

The construction proceeds from a geometric decomposition of the scattering surface into a collection of ``coarse patches'', each one of which may span several wavelengths.
Each coarse patch is endowed with a coarse discretization which barely resolves the wavelength (typically about 3 points per wavelength are used), yet nevertheless captures the multiple scattering effects from trapping.
Then each coarse patch is partitioned into a number of ``fine patches'' which typically span at most one wavelength. Such a partition results in a covering of the scattering surface by a collection of fine patches and a corresponding fine grid. In particular, every fine patch is uniquely associated with a parent coarse patch, so that a two-level pair of decompositions of the surface results. The effects of trapping are then mitigated by inverting the coarse-grid matrix
and transferring the resulting approximate solution to the fine grid by
interpolation. The coarse and fine patches and discretizations considered in this paper are based on the rectangular-polar (RP) method~\cite{BrunoGarza2020,JimenezBauingerBruno}, with fine-grid matrix-vector products accelerated by means of the IFGF method~\cite{BauingerBruno2021,bauinger2021interpolated}.
The proposed preconditioning framework, however, is not tied to RP meshes, and it can equally well be formulated within a wide variety of integral-equation discretization schemes.

Two related preconditioning strategies are developed.
The first one, a fine/coarse two-level preconditioner, represents global multiple-scattering effects on a coarse discretization of the entire scattering geometry.
Building upon this approach, the second strategy restricts the application of the two-level preconditioner to the regions responsible for strong wave trapping, such as the nacelles of an aircraft.
The numerical results presented in Section~\ref{sec:numerics} indicate that the proposed two-level integral preconditioner can substantially reduce iteration counts in strongly trapping configurations, which underscores its potential as a tool for large-scale wave-scattering simulation.

We note that coarse meshes have been used as preconditioners for finite-difference and finite-element discretizations of the Helmholtz equation; see e.g.~\cite{bootland2021comparison,gander2015analysis,galkowski2026convergence}. In that context the coarse mesh serves to communicate global information among local subproblems at each iteration of the solver. Our coarse-grid approach, in contrast, serves to resolve the strong multiple scattering caused by trapping. Related ideas have also been used in the integral-equation setting. In~\cite{ho2012fast}, fast direct solvers were used to construct block-Jacobi
preconditioners, with one block per scatterer, which greatly reduced the GMRES
iteration counts for a sound-hard multiple-scattering problem. Similar ideas based on $\mathcal{H}$-matrices have been used for domain-decomposition preconditioning in electromagnetic scattering~\cite{martin2024domain}. The present contribution differs from these in two respects. First, rather than building approximate matrix inverses by means of fast direct solvers or $\mathcal{H}$-matrices, we use a novel coarse-grid approximation which, for many problems of practical interest, is small enough to be inverted by Gaussian elimination. (The coarse-grid matrix could itself be inverted by means of fast direct solvers
or $\mathcal{H}$-matrices~\cite{martinsson2019fast,hackbusch2015hierarchical},
but we do not pursue this possibility here.)  Second, we apply this preconditioner to handle the ill-conditioning that arises due to trapping configurations possibly occurring between scatterers, and we demonstrate numerically that it remains effective even when it is restricted to the strongly trapping portion of the scatterer.

The remainder of this paper is organized as follows.
Section~\ref{sec:prelim} reviews the combined-field integral equation, its rectangular-polar discretization, including the coarse/fine patch hierarchy, and the IFGF acceleration method.
Section~\ref{sec:precond} introduces the two-level preconditioner and its localized variant, Section~\ref{sec:numerics} presents numerical results, and Section~\ref{sec:conclusions} presents our conclusions.

%=====================================================================
\section{Preliminaries}\label{sec:prelim}

%---------------------------------------------------------------------
\subsection{Helmholtz equation, scattering operators and the combined-field equation}\label{sec:helmholtz}

We are concerned with the problem of scattering of time-harmonic acoustic waves by a bounded obstacle $\Omega\subset\R^d$ with $d = 3$, (but see remark~\ref{rem:3d}) with boundary $\Gamma=\partial\Omega$. For definiteness we restrict attention to sound-soft obstacles: given an incident field $u^i$ that satisfies the Helmholtz equation in a neighborhood of $\overline{\Omega}$, the scattered field $u^s$ is sought as the solution of the exterior Dirichlet problem
\begin{equation}\label{eq:helmholtz}
  \left\{
  \begin{aligned}
    &\Delta U^s(x) + k^2 U^s(x) = 0, && x\in\R^3\setminus\overline{\Omega},\\
    &U^s(x) = -U^i(x), && x\in\Gamma,\\
    &\lim_{|x|\to\infty}|x|\left(\frac{\partial U^s}{\partial |x|} - ikU^s\right) = 0,
  \end{aligned}
  \right.
\end{equation}
where $k>0$ denotes the wavenumber and $\lambda = 2\pi/k$ the corresponding wavelength; the total field is given by $u = u^i + u^s$.

Our treatment of~\eqref{eq:helmholtz} is based on use of the three-dimensional Helmholtz Green function
\begin{equation}\label{eq:green}
  G_k(x,y) = \frac{e^{ik|x-y|}}{4\pi|x-y|},
\end{equation}
together with the associated single- and double-layer potentials
\begin{equation}\label{eq:potentials}
  \mathcal{S}_k[\varphi](x) = \int_\Gamma G_k(x,y)\varphi(y)\,dS(y), \qquad
  \mathcal{D}_k[\varphi](x) = \int_\Gamma \frac{\partial G_k(x,y)}{\partial\nu(y)}\varphi(y)\,dS(y), \qquad x\in\R^3\setminus\Gamma,
\end{equation}
where $\nu$ denotes the outward unit normal to $\Gamma$. The corresponding single- and double-layer boundary integral operators are obtained by letting the target point $x$ lie on $\Gamma$:
\begin{equation}\label{eq:bio}
  S_k[\varphi](x) = \int_\Gamma G_k(x,y)\varphi(y)\,dS(y), \qquad
  D_k[\varphi](x) = \int_\Gamma \frac{\partial G_k(x,y)}{\partial\nu(y)}\varphi(y)\,dS(y), \qquad x\in\Gamma,
\end{equation}
where the integral defining $D_k$ is understood in the sense of the direct value~\cite{colton2019inverse}. Following~\cite{brakhage1965dirichlet,colton1983integral}, the scattered field is sought as the combined-field potential
\begin{equation}\label{eq:cfie_rep}
  U^s(x) = \mathcal{D}_k[\varphi](x) - i\gamma\,\mathcal{S}_k[\varphi](x), \qquad x\in\R^3\setminus\overline{\Omega},
\end{equation}
for a coupling parameter $\gamma\neq 0$ (here we take $\gamma = k$ in all cases). In view of the well-known jump relations for the double-layer potential, the boundary condition in~\eqref{eq:helmholtz} is satisfied provided the density $\varphi$ solves the combined-field integral equation (CFIE)
\begin{equation}\label{eq:cfie}
  A_{k,\gamma}[\varphi](x) := \frac{1}{2}\varphi(x) + D_k[\varphi](x) - i\gamma\,S_k[\varphi](x) = -U^i(x), \qquad x\in\Gamma.
\end{equation}
As is well known, for real $k>0$ and $\gamma\neq 0$ the operator $A_{k,\gamma}$ is invertible in appropriate function spaces~\cite{colton1983integral,colton2019inverse}, so that~\eqref{eq:cfie} admits a unique solution $\varphi$; once $\varphi$ has been obtained, the scattered field is produced everywhere outside $\Gamma$ by direct evaluation of~\eqref{eq:cfie_rep}.

Equation~\eqref{eq:cfie} is a second-kind integral equation, and its discretizations are therefore well suited to Krylov-subspace iterative solvers such as GMRES~\cite{saad1986gmres}. For \emph{trapping} obstacles, however, including cavities and other structures in which waves undergo many reflections before escaping, convergence can be slow, with hundreds of GMRES iterations required to reach a prescribed tolerance~\cite{marchand2022applying}; see Section~\ref{sec:numerics} for examples. The main contribution of this paper is the preconditioner introduced in Section~\ref{sec:precond}, which largely eliminates this difficulty, often reducing the iteration count to only a few tens of iterations even for strongly trapping obstacles.

\begin{remark}\label{rem:3d} For definiteness, we restrict our presentation to three-dimensional scattering problems ($d=3$), which are considerably more challenging than the two-dimensional case. Under mild assumptions which appear to hold numerically, Theorem~1.6 of~\cite{marchand2022applying} predicts that the number of unpreconditioned GMRES iterations required to reach a prescribed tolerance for strongly trapping obstacles grows as $O(k^{d-1})$. The methods presented here extend directly to two dimensions, where numerical experience suggests that the corresponding preconditioner is equally effective at reducing GMRES iteration counts. In both two and three dimensions, we have observed that the iteration count grows only very slowly with frequency when the preconditioner is applied. \end{remark}

\subsection{Numerical discretization via the rectangular-polar method}\label{sec:rp}

The discretization of~\eqref{eq:cfie} used in this paper is based on the rectangular-polar (RP) method~\cite{BrunoGarza2020,JimenezBauingerBruno}, which relies on a representation of the scattering surface as a union of non-overlapping parametrized patches, Chebyshev expansions of the unknown density on each patch, and suitable singularity-resolving changes of variables. The proposed preconditioner requires two such discretizations---a coarse one and a fine one---which are obtained from a three-level hierarchy of patches, as described in what follows.

\subsubsection{Geometry patches} 
We assume the surface $\Gamma$ is given as the union
\begin{equation}\label{eq:geom_patches}
  \Gamma = \bigcup_{q=1}^{Q}\Gamma^q, \qquad \Gamma^q = y^q\big([-1,1]^2\big),
\end{equation}
of $Q$ non-overlapping ``logical quadrilaterals''~\cite{JimenezBauingerBruno} (which intersect at most along their boundaries), each one of which is the image of the reference square $[-1,1]^2$ under a smooth parametrization $y^q:[-1,1]^2\to\R^3$; physical edges and corners of $\Gamma$ may only occur at patch boundaries. We refer to the patches $\Gamma^q$ as \emph{geometry patches}. Since the geometry patches are dictated by the geometric description of $\Gamma$, they may be arbitrarily large in terms of the wavelength $\lambda$; the coarse and fine patches used for discretization are obtained from them by subdivision in parameter space. To describe this subdivision, for a given parametrization $y$ and a given parameter rectangle $R=[u_1,u_2]\times[v_1,v_2]\subseteq[-1,1]^2$, we define the maximal coordinate-line lengths
\begin{equation}\label{eq:extents}
  \ell_u(y;R) = \max_{v\in[v_1,v_2]}\int_{u_1}^{u_2}\left|\frac{\partial y}{\partial u}(u,v)\right|du, \qquad
  \ell_v(y;R) = \max_{u\in[u_1,u_2]}\int_{v_1}^{v_2}\left|\frac{\partial y}{\partial v}(u,v)\right|dv,
\end{equation}
which measure the physical extent of the surface section $y(R)$ along the $u$ and $v$ parameter directions. (In practice the maxima in~\eqref{eq:extents} are estimated by sampling a fixed number e.g 20 of coordinate lines, and the arc-length integrals are evaluated by means of Fej\'er's first quadrature rule.) Further, for a rectangle $R$ we let $\tau_R:[-1,1]^2\to R$ denote the affine map from the reference square onto $R$.

\subsubsection{Coarse Patches}Given a coarse size parameter $L_c$ (expressed in wavelengths), each geometry patch is subdivided by recursive bisection in parameter space: starting from $R=[-1,1]^2$, a rectangle $R$ is accepted if $\ell_u(y^q;R)<L_c\lambda$ and $\ell_v(y^q;R)<L_c\lambda$; otherwise $R$ is bisected along the parameter direction of larger extent, and the procedure is applied to each of the two resulting halves. Collecting the rectangles produced in this manner for all geometry patches and enumerating them globally, we obtain rectangles $R_c^j$ contained in the parameter square of a parent geometry patch $q(j)$, and, with them, the \emph{coarse patches}
\begin{equation}\label{eq:coarse_patches}
  \Gamma_c^j = y_c^j\big([-1,1]^2\big), \qquad y_c^j = y^{q(j)}\circ\tau_{R_c^j}, \qquad j = 1,\dots,Q_c.
\end{equation}
Throughout this paper the value $L_c=3$ is used, so that each coarse patch is of size no larger than $3\lambda\times 3\lambda$.

\subsubsection{Fine Patches}Given a fine size parameter $L_f<L_c$, each coarse patch is in turn subdivided \emph{uniformly} in parameter space. For the coarse patch $\Gamma_c^j$, the number $n_u^j$ of subdivisions along the $u$ direction is taken to equal the smallest integer $n\geq\ceil{\ell_u(y_c^j;[-1,1]^2)/(L_f\lambda)}$ for which each one of the $n$ rectangles $[-1+2(i-1)/n,\,-1+2i/n]\times[-1,1]$ ($1\le i\le n$) has $u$-extent $\ell_u(y_c^j;\cdot)$ smaller than $L_f\lambda$; the number $n_v^j$ of subdivisions along the $v$ direction is determined analogously. Letting $R^{j,p}$ ($p=1,\dots,n_u^jn_v^j$) denote the resulting $n_u^j\times n_v^j$ congruent sub-rectangles of $[-1,1]^2$, we obtain the \emph{fine patches}
\begin{equation}\label{eq:fine_patches}
  \Gamma_f^{j,p} = y_f^{j,p}\big([-1,1]^2\big), \qquad y_f^{j,p} = y_c^j\circ\tau_{R^{j,p}}, \qquad p = 1,\dots,n_u^jn_v^j, \quad j=1,\dots,Q_c,
\end{equation}
so that $\Gamma_c^j = \bigcup_{p}\Gamma_f^{j,p}$; in particular, each fine patch is associated with a unique parent coarse patch. Throughout this paper unless otherwise specified the value $L_f=1$ is used, so that each fine patch is of size no larger than $\lambda\times\lambda$. We denote by $\mathcal{Q}_c=\{\Gamma_c^j\}$ and $\mathcal{Q}_f=\{\Gamma_f^{j,p}\}$ the collections of coarse and fine patches, respectively.

\begin{remark}
    In some of the numerical examples in this paper the preconditioner is not applied for the purpose of comparison. In such cases The set of fine patches $\mathcal{Q}_f$ are obtained by directly subdividing the geometry patches~\eqref{eq:geom_patches} using the method described in this section.
\end{remark}

\subsubsection{Integral Equation discretization via the Rectangular Polar Method}  Each coarse (resp.\ fine) patch is discretized by means of an $N_c\times N_c$ (resp.\ $N_f\times N_f$) tensor-product Chebyshev grid, namely, the image under the patch parametrization of the grid $\{(t_a^{N},t_b^{N}) : 0\le a,b\le N-1\}$, where $N=N_c$ (resp.\ $N=N_f$) and where
\begin{equation}\label{eq:cheb_nodes}
  t_a^{N} = \cos\left(\frac{2a+1}{2N}\pi\right), \qquad a = 0,\dots,N-1,
\end{equation}
denote the Chebyshev--Gauss nodes~\cite{JimenezBauingerBruno}. Typical values used in this paper are $N_c=N_f=10$, which, in view of the patch sizes $L_c\lambda$ and $L_f\lambda$, yield approximately $N_c/L_c\approx 3.3$ points per wavelength on the coarse grid and $N_f/L_f=10$ points per wavelength on the fine grid. The resulting coarse and fine surface grids are denoted by $\mathcal{P}_c^g$ and $\mathcal{P}_f^g$, and they contain $n_c = Q_cN_c^2$ and $n_f = N_f^2\sum_{j=1}^{Q_c}n_u^jn_v^j$ points, respectively. For later reference we also denote by $\mathcal{P}_f^g(j)=\bigcup_p\big(\text{grid on }\Gamma_f^{j,p}\big)$ the set of fine-grid points contained in the coarse patch $\Gamma_c^j$.

\begin{remark}\label{rem:small_patches}
  A geometry patch whose extents are already smaller than $L_c\lambda$ is not subdivided by the coarse-stage procedure, and it is therefore used as a coarse patch without modification. This is sub-optimal, since the $N_c\times N_c$ grid on such a patch provides more than $N_c/L_c$ points per wavelength, and thus unnecessarily increases the size $n_c$ of the coarse problem. The geometries considered in this paper, however, do not contain sufficiently many small geometry patches for this effect to be noticeable.
\end{remark}

Both the coarse and fine discretizations of~\eqref{eq:cfie} are produced by the RP method; we describe it for a generic patch $\Gamma^P = y^P([-1,1]^2)$, which may be either a coarse or a fine patch, with an $N\times N$ Chebyshev grid. Writing a surface integral operator $I[\varphi](x) = \int_\Gamma K(x,y)\varphi(y)\,dS(y)$ (with $K$ equal to either $G_k$ or $\partial G_k/\partial\nu$) as a sum of patch contributions, the contribution of $\Gamma^P$ is expressed in the parametric form
\begin{equation}\label{eq:patch_op}
  I^P[\varphi](x) = \int_{[-1,1]^2}K\big(x,y^P(u,v)\big)\,\varphi^P(u,v)\,J^P(u,v)\,du\,dv,
\end{equation}
where $\varphi^P = \varphi\circ y^P$ and where $J^P$ denotes the surface Jacobian. The density $\varphi^P$ is represented by the Chebyshev expansion
\begin{equation}\label{eq:cheb_expansion}
  \varphi^P(u,v)\approx\sum_{n=0}^{N-1}\sum_{m=0}^{N-1}a^P_{n,m}T_n(u)T_m(v),
\end{equation}
whose coefficients $a^P_{n,m}$ are obtained from the grid values of $\varphi^P$ by means of the discrete orthogonality of the Chebyshev polynomials~\cite[eq.~(53)]{JimenezBauingerBruno}. Following~\cite{JimenezBauingerBruno}, the evaluation of~\eqref{eq:patch_op} at a target point $x$ depends on the distance $\operatorname{dist}(x,\Gamma^P)$ relative to a proximity threshold $\delta>0$. In contrast with~\cite{JimenezBauingerBruno}, where a single proximity distance is used for the complete surface, in this paper the threshold is set relative to the size of the patch containing the target point: denoting by $\Gamma^{P(x)}$ the patch on whose grid $x$ lies, by $h_x$ the mean of the three side lengths of the axis-aligned bounding box of the grid points of $\Gamma^{P(x)}$, and by $\eta>0$ a prescribed fraction ($\eta=0.15$ unless otherwise indicated), we set $\delta=\delta_x=\eta\,h_x$. In practice the distance $\operatorname{dist}(x,\Gamma^P)$ is approximated by the minimum distance from $x$ to the grid points of $\Gamma^P$, and every target point is treated as singular with respect to its own patch. For \emph{regular} targets, $\operatorname{dist}(x,\Gamma^P)>\delta_x$, the integrand is smooth and~\eqref{eq:patch_op} is evaluated by means of Fej\'er's first quadrature rule,
\begin{equation}\label{eq:fejer}
  I^P[\varphi](x)\approx\sum_{a=0}^{N-1}\sum_{b=0}^{N-1}K\big(x,y^P(t_a^N,t_b^N)\big)\,\varphi^P(t_a^N,t_b^N)\,J^P(t_a^N,t_b^N)\,w_a^Nw_b^N,
\end{equation}
where $w_a^N$ denote the Fej\'er weights. For \emph{singular and near-singular} targets, $\operatorname{dist}(x,\Gamma^P)\le\delta_x$, in turn, the expansion~\eqref{eq:cheb_expansion} is substituted into~\eqref{eq:patch_op}, which yields
\begin{equation}\label{eq:rp_weights}
  I^P[\varphi](x)\approx\sum_{n=0}^{N-1}\sum_{m=0}^{N-1}a^P_{n,m}\,\beta^{P}_{n,m}(x), \qquad
  \beta^{P}_{n,m}(x) = \int_{[-1,1]^2}K\big(x,y^P(u,v)\big)T_n(u)T_m(v)J^P(u,v)\,du\,dv.
\end{equation}
The density-independent integrals $\beta^P_{n,m}(x)$ are precomputed with high accuracy for all relevant target points: denoting by $(\bar u,\bar v)$ the parameter-space coordinates of the point of $\Gamma^P$ closest to $x$, an RP change of variables, which is polar in nature around $(\bar u,\bar v)$ and which, by means of a smooth one-dimensional reparametrization in each parameter direction, clusters integration points around $(\bar u,\bar v)$, cancels the kernel singularity and yields high-order accuracy~\cite{BrunoGarza2020}; see~\cite[Sec.~4.2]{JimenezBauingerBruno} for full details. Since discretizations are refined by partitioning patches while keeping the number of points per patch fixed, the cost of evaluating all singular and near-singular interactions grows only linearly with the number of discretization points~\cite{JimenezBauingerBruno}.

Imposing~\eqref{eq:cfie} at the grid points $x_\ell$ of either the coarse or the fine grid, and letting the unknowns be the grid values $\varphi_\ell\approx\varphi(x_\ell)$, we obtain the linear systems
\begin{equation}\label{eq:linear_systems}
  A_c\,\varphi_c = f_c, \qquad A_f\,\varphi_f = f_f, \qquad A_c\in\C^{n_c\times n_c},\quad A_f\in\C^{n_f\times n_f},
\end{equation}
where $(f_c)_\ell = -u^i(x_\ell)$ for $x_\ell\in\mathcal{P}_c^g$ and $(f_f)_\ell = -u^i(x_\ell)$ for $x_\ell\in\mathcal{P}_f^g$. The fine-grid matrix $A_f$ provides the accurate discretization whose solution is sought; the coarse-grid matrix $A_c$ is only used, in Section~\ref{sec:precond}, for preconditioning purposes.

%---------------------------------------------------------------------
\subsection{Fast matrix-vector products via the IFGF method}\label{sec:ifgf}

The direct evaluation of the regular interactions~\eqref{eq:fejer} over all patches and all target points requires $\mathcal{O}(n_f^2)$ operations per application of $A_f$, which is prohibitive for acoustically large problems. Following~\cite{JimenezBauingerBruno}, these interactions are instead evaluated by means of the Interpolated Factored Green Function (IFGF) method~\cite{BauingerBruno2021}, which we briefly review in what follows using the notation of~\cite{BauingerBruno2021}. (For consistency with Section~\ref{sec:helmholtz} we denote the wavenumber by $k$ instead of the symbol $\kappa$ used in that reference.)

Summing~\eqref{eq:fejer} over all patches, the regular interactions take the form of the discrete operator
\begin{equation}\label{eq:ifgf_sum}
  I(x_\ell) = \sum_{\substack{m=1\\ m\neq\ell}}^{N} a_m\,G(x_\ell,x_m), \qquad \ell=1,\dots,N,
\end{equation}
on the set $\Gamma_N=\{x_1,\dots,x_N\}$ of surface discretization points, where $G=G_k$, and where the coefficients $a_m\in\C$ equal products of density values, Jacobians and quadrature weights. (The double-layer kernel $\partial G_k/\partial\nu$ is treated similarly, on the basis of a corresponding factorization~\cite[Sec.~3.1]{JimenezBauingerBruno}.) For a source box $B(x_S,H)$ of side $H$ centered at $x_S$, the IFGF method relies on the factorization
\begin{equation}\label{eq:ifgf_factor}
  G(x,x') = G(x,x_S)\,g_S(x,x'), \qquad g_S(x,x') = \frac{|x-x_S|}{|x-x'|}\,e^{ik(|x-x'|-|x-x_S|)}, \qquad x'\in B(x_S,H),
\end{equation}
into a \emph{centered factor} $G(x,x_S)$, which is independent of the source point $x'$, and an \emph{analytic factor} $g_S$. Accordingly, the field generated by the sources $x_m\in B(x_S,H)$ may be expressed in the form
\begin{equation}\label{eq:ifgf_box_field}
  I_S(x) = G(x,x_S)\,F_S(x), \qquad F_S(x) = \sum_{x_m\in B(x_S,H)}a_m\,g_S(x,x_m).
\end{equation}
In terms of the $x_S$-centered spherical coordinates $(r,\theta,\phi)$ of the target point $x$ and the singularity-resolving radial variable $s = h/r$, where $h=\sqrt{3}H/2$ denotes the radius of the box, the analytic factor $g_S$ is an analytic function of $(s,\theta,\phi)$ for $0\le s<1$, up to and including $s=0$ ($r=\infty$)~\cite[Cor.~1]{BauingerBruno2021}. For targets at a distance of at least $H$ from the box, for which $s\le\sqrt{3}/3$, the function $F_S$ can therefore be accurately evaluated by interpolation over a bounded region of $(s,\theta,\phi)$-space. To this end, the IFGF method partitions this region into \emph{cone domains} $E_\gamma = E^s_{\gamma_1}\times E^\theta_{\gamma_2}\times E^\phi_{\gamma_3}$, whose images $C_\gamma$ under the spherical change of variables are called \emph{cone segments}, and it interpolates $F_S$ within each cone segment by means of a tensor-product Chebyshev interpolant based on $P=P_sP_{\mathrm{ang}}^2$ points, with $P_s$ (resp.\ $P_{\mathrm{ang}}$) points along the radial (resp.\ each angular) variable. The interpolation error remains essentially constant provided the cone-segment interval sizes are held fixed for $kH<1$ and decrease like $1/(kH)$ for $kH\ge1$~\cite[Thms.~1 and~2]{BauingerBruno2021}.

These single-box interpolation ideas are applied recursively on the basis of a $D$-level octree of boxes $B_k^d$ ($1\le d\le D$) of sides $H_d=H_1/2^{d-1}$, where the single level-$1$ box contains $\Gamma_N$. Each box $B_k^d$ is endowed with a set of cone segments whose angular and radial spans are halved from one level to the next in the $kH_d\geq 1$ regime, and with the sets of its \emph{neighbors} (adjacent level-$d$ boxes) and \emph{cousins} (non-neighboring level-$d$ children of the neighbors of the parent of $B_k^d$). At the finest level $d=D$, the factors $F_S$ are evaluated directly at the cone-segment interpolation points of each box. Then, proceeding from $d=D$ to $d=3$, the field generated by each box is obtained, by interpolation, at all surface points contained in its cousin boxes, and, also by interpolation, at the cone-segment interpolation points of its parent box---where, after multiplication by the ratio of the child and parent centered factors, it contributes to the parent-level factor $F_S$. Since contributions from cousins at all levels exhaust all non-neighboring interactions, and since the number of cone-segment interpolation points per level remains essentially independent of $d$, the overall procedure evaluates~\eqref{eq:ifgf_sum} at a cost of $\mathcal{O}(N\log N)$ operations~\cite{BauingerBruno2021}.

In the combined IFGF/RP algorithm~\cite{JimenezBauingerBruno}, interactions between neighboring boxes at the finest level $d=D$ are not handled by the IFGF method; instead, they are evaluated directly, via~\eqref{eq:fejer} for regular target points and via~\eqref{eq:rp_weights} for singular and near-singular target points. The overall cost of a single application of $A_f$ is therefore $\mathcal{O}(n_f\log n_f)$. We emphasize that the matrix $A_f$ is never formed: in the spirit of iterative linear algebra, only the products $A_f x$ for given vectors $x\in\C^{n_f}$ are required, and these are produced by means of the IFGF/RP algorithm. The coarse matrix $A_c$, in contrast, is assembled explicitly, as discussed in Section~\ref{sec:precond}.

%=====================================================================
\section{Two-level preconditioner}\label{sec:precond}

%---------------------------------------------------------------------
\subsection{Preconditioner construction}\label{sec:precond_intro}

For obstacles exhibiting trapping, the large GMRES iteration counts mentioned in Section~\ref{sec:helmholtz} arise primarily from long-range multiple scattering, that is, from waves that undergo many reflections between distant portions of a trapping region of the scatterer, such as the interior of a cavity or an engine nacelle, before escaping the geometry. These multiple-scattering processes are global with respect to the trapping region, though not necessarily with respect to the complete scatterer; they often involve well-separated patches within that region, and they are not captured by block-diagonal preconditioners when the interacting patches lie in different blocks. The two-level preconditioner introduced in this section resolves such processes on the coarse discretization of Section~\ref{sec:rp} which contains sufficiently few unknowns that the corresponding coarse matrix $A_c$ can be inverted by direct methods, and it then transfers the result to the fine discretization by means of inexpensive interpolation operators.

In detail, we let $\mathcal{P}_c\cong\C^{n_c}$ and $\mathcal{P}_f\cong\C^{n_f}$ denote the spaces of grid functions defined on the coarse and fine grids $\mathcal{P}_c^g$ and $\mathcal{P}_f^g$, respectively, and we consider the corresponding discrete operators $A_c$ and $A_f$ in~\eqref{eq:linear_systems}. As indicated in Section~\ref{sec:ifgf}, the fine operator $A_f$ is only accessed through matrix-vector products produced by the IFGF/RP algorithm. The coarse operator $A_c$, in turn, is assembled as a dense $n_c\times n_c$ matrix by direct evaluation of all RP interactions on the coarse grid (without recourse to the IFGF method), and its LU factorization is computed once, during a setup stage, and stored for use in every subsequent application of the preconditioner. (In this work we use use ScaLAPACK~\cite{scalapack} to perform the LU factorization).

In addition, the two-level preconditioner employs transfer operators
\begin{equation}\label{eq:transfer}
  U:\mathcal{P}_c\to\mathcal{P}_f, \qquad V:\mathcal{P}_f\to\mathcal{P}_c, \qquad (U\in\C^{n_f\times n_c},\ V\in\C^{n_c\times n_f}),
\end{equation}
which represent interpolation from the coarse discretization to the fine discretization and vice versa; the specific transfer operators used in this paper are described below in this section.

The goal is to use the inverse $A_c^{-1}$ to construct a near-inverse of the matrix $A_f$. The matrix $A_c^{-1}$ may not itself be used for this purpose, of course, on account of the difference in matrix sizes. The direct use of the transfer operators~\eqref{eq:transfer} is also unsuitable: although $UA_cV$ is an $n_f\times n_f$ matrix it is necessarily singular, since its rank does not exceed $n_c<n_f$. An invertible $n_f\times n_f$ coarse-grid approximation of $A_f$ can nevertheless be obtained, for a given parameter $\alpha\neq0$, by completing $UA_cV$ with a multiple of the identity on the complement of the coarse subspace:
\begin{equation}\label{eq:M}
  M = \alpha I_f + U(A_c-\alpha I_c)V = UA_cV + \alpha(I_f-UV),
\end{equation}
where $I_f$ and $I_c$ denote the identity matrices on $\mathcal{P}_f$ and $\mathcal{P}_c$, respectively. As shown in what follows, the inverse $M^{-1}$ can be evaluated at a cost only marginally higher than that required for the inversion of $A_c$, and it is used as a right preconditioner for $A_f$: GMRES is applied to the system
\begin{equation}\label{eq:right_precond}
  A_fM^{-1}\psi = f_f, \qquad \varphi_f = M^{-1}\psi,
\end{equation}
so that, in particular, the residuals monitored by GMRES coincide with the residuals of the original fine-grid system~\eqref{eq:linear_systems}.

We first consider transfer operators satisfying
\begin{equation}\label{eq:VU_identity}
  VU = I_c,
\end{equation}
that is, transfer operators for which the fine-to-coarse operator $V$ is a left inverse of the coarse-to-fine operator $U$. A natural choice satisfying~\eqref{eq:VU_identity}, for any $U$ of full column rank, is given by the Moore--Penrose pseudoinverse
\begin{equation}\label{eq:pinv}
  V = U^\dagger = (U^*U)^{-1}U^*,
\end{equation}
in which case $UV=UU^\dagger$ is the orthogonal projector onto $\operatorname{Im}(U)$; more generally, for any left inverse $V$ of $U$ the matrix $UV$ is a (possibly oblique) projector onto $\operatorname{Im}(U)$. The following lemma establishes the invertibility of $M$ under the condition~\eqref{eq:VU_identity}, and it provides an explicit expression for its inverse.

\begin{lemma}\label{lem:Minv}
  Let $\alpha\neq0$, and assume~\eqref{eq:VU_identity} holds. Then
  \begin{enumerate}[(i)]
    \item $\Pi=UV$ is a projector, and $\mathcal{P}_f = \operatorname{Im}(U)\oplus\operatorname{Ker}(V)$;
    \item $MUy = UA_cy$ for all $y\in\mathcal{P}_c$, and $Mz=\alpha z$ for all $z\in\operatorname{Ker}(V)$;
    \item $\det M = \alpha^{n_f-n_c}\det A_c$;
    \item if $A_c$ is invertible, then $M$ is invertible and
      \begin{equation}\label{eq:Minv}
        M^{-1} = UA_c^{-1}V + \alpha^{-1}(I_f-UV).
      \end{equation}
  \end{enumerate}
\end{lemma}
\begin{proof}
  (i) In view of~\eqref{eq:VU_identity}, $\Pi^2 = U(VU)V = \Pi$. Every $x\in\mathcal{P}_f$ may be written as $x = \Pi x + (I_f-\Pi)x$, where $\Pi x\in\operatorname{Im}(U)$ and $V(I_f-\Pi)x = Vx - (VU)Vx = 0$. Further, if $Uy\in\operatorname{Ker}(V)$ then $y = VUy = 0$, so that $\operatorname{Im}(U)\cap\operatorname{Ker}(V)=\{0\}$. (ii) Using~\eqref{eq:M} and~\eqref{eq:VU_identity} we obtain $MUy = UA_c(VU)y + \alpha(Uy - U(VU)y) = UA_cy$, and, for $z\in\operatorname{Ker}(V)$, $Mz = UA_cVz + \alpha(z-UVz) = \alpha z$. (iii) Since $VU=I_c$, the matrix $U$ has full column rank. Letting $W\in\C^{n_f\times(n_f-n_c)}$ denote a matrix whose columns form a basis of $\operatorname{Ker}(V)$, point (i) tells us that $T=[U\ W]$ is invertible, while point (ii) gives $MT = T\diag(A_c,\alpha I)$; the claim follows by taking determinants. (iv) Denoting by $X$ the right-hand side of~\eqref{eq:Minv} and using~\eqref{eq:VU_identity}, we obtain
  \[
    MX = UA_cVUA_c^{-1}V + \alpha^{-1}UA_c(V-VUV) + \alpha(U-UVU)A_c^{-1}V + (I_f-UV)^2 = UV + (I_f-UV) = I_f,
  \]
  and the proof is complete.
\end{proof}

Under the condition~\eqref{eq:VU_identity}, therefore, each application of the preconditioner $M^{-1}$ requires a single solution of a coarse system with the stored LU factors of $A_c$, together with applications of the transfer operators $U$ and $V$. If, in addition, $UV$ approximates $I_f$ with sufficient accuracy on the physically relevant solution space, and $A_c$ accurately represents the action of $A_f$ on that space, then $M$ provides an approximation of $A_f$, and $M^{-1}$ accordingly provides a natural two-level preconditioner. 

%A theoretical discussion of these properties is presented in Section~\ref{sec:theory}.

\subsubsection{Transfer operators.} The coarse-to-fine operator $U$ used in this paper is a rectangular block-diagonal matrix,
\begin{equation}\label{eq:U_blocks}
  U = \diag(U_1,\dots,U_{Q_c}), \qquad U_j\in\C^{n_u^jn_v^jN_f^2\times N_c^2},
\end{equation}
where the fine and coarse unknowns are ordered patch by patch, and where the block $U_j$ maps the grid values on the coarse patch $\Gamma_c^j$ to the grid values on the fine-grid points $\mathcal{P}_f^g(j)$ contained in that coarse patch. In detail, $U_j$ evaluates the degree-$(N_c-1)$ tensor-product Chebyshev interpolant of the coarse-patch grid values, in the coarse parameter variables $(u,v)$, at the fine-grid nodes $\tau_{R^{j,p}}(t_a^{N_f},t_b^{N_f})$ for all $p=1,\dots,n_u^jn_v^j$ and $0\le a,b\le N_f-1$. Denoting by $L^{N_c}_e$ ($0\le e\le N_c-1$) the Lagrange basis polynomials associated with the nodes $t_e^{N_c}$, the entries of $U_j$ are thus given by products $L^{N_c}_e(\hat u)\,L^{N_c}_{e'}(\hat v)$, where $(\hat u,\hat v)$ ranges over the fine-grid nodes in coarse parameter coordinates. Since the fine subdivision of each coarse patch is uniform, the block $U_j$ depends only on the split numbers $(n_u^j,n_v^j)$ and on $N_c$ and $N_f$---and not on the geometry of the patch. The matrix $U$ therefore contains only a small number of \emph{distinct} blocks, one for each pair $(n_u,n_v)$ that occurs among the coarse patches. Further, each block $U_j$ has full column rank provided $n_u^jN_f\ge N_c$ and $n_v^jN_f\ge N_c$ (and, in particular, whenever $N_f\ge N_c$): indeed, if $U_jy=0$ then the corresponding interpolating polynomial, which is of degree at most $N_c-1$ in each variable, vanishes on a tensor-product grid containing at least $N_c$ distinct nodes in each parameter direction, and it therefore vanishes identically, so that $y=0$.

For the fine-to-coarse operator $V$, one natural choice is given by the corresponding interpolation matrix from the fine grid to the coarse grid, which evaluates, at each coarse-grid node, the Chebyshev interpolant on the fine patch containing that node. (In the case $N_f\ge N_c$ this choice satisfies~\eqref{eq:VU_identity} exactly, since the restriction of a polynomial of degree at most $N_c-1$ to each fine patch is reproduced exactly by the degree-$(N_f-1)$ fine-patch interpolant.) In this paper, however, we use instead the pseudoinverse~\eqref{eq:pinv}, for which we have observed computationally that GMRES converges in slightly fewer iterations. In view of~\eqref{eq:U_blocks}, $V=U^\dagger$ is itself block diagonal,
\begin{equation}\label{eq:V_blocks}
  V = \diag(V_1,\dots,V_{Q_c}), \qquad V_j = (U_j^*U_j)^{-1}U_j^*,
\end{equation}
and, since $U$ contains only a small number of distinct blocks, the $N_c^2\times N_c^2$ matrices $U_j^*U_j$ (of size $100\times100$ for $N_c=10$) need only be Cholesky-factored once for each distinct block. The computational cost of the construction of $V$ is therefore negligible in comparison with the cost of the LU factorization of $A_c$.

\begin{remark} The preconditioner may also be constructed at low computational cost when the condition~\eqref{eq:VU_identity} does not hold. To do this we write $M=\alpha I_f + UCV$ with $C = A_c-\alpha I_c$ and we apply the Woodbury formula~\cite{hager1989updating}
\begin{equation}\label{eq:woodbury}
  (B+UCV)^{-1} = B^{-1} - B^{-1}U\left(C^{-1}+VB^{-1}U\right)^{-1}VB^{-1}
\end{equation}
with $B=\alpha I_f$, which yields the expressions
\begin{equation}\label{eq:Minv_general}
  M^{-1} = \frac{1}{\alpha}I_f - \frac{1}{\alpha^2}U\left[(A_c-\alpha I_c)^{-1}+\frac{1}{\alpha}VU\right]^{-1}V
         = \frac{1}{\alpha}I_f - \frac{1}{\alpha^2}U\left[I_c+\frac{1}{\alpha}(A_c-\alpha I_c)VU\right]^{-1}(A_c-\alpha I_c)V.
\end{equation}
The second expression in~\eqref{eq:Minv_general} only requires the inversion of a single $n_c\times n_c$ matrix, and, as is easily verified by direct multiplication, it remains valid whenever the matrix $K_\alpha = I_c+\alpha^{-1}(A_c-\alpha I_c)VU$ is invertible, even if $A_c-\alpha I_c$ is not. In fact, Sylvester's determinant identity gives $\det M = \alpha^{n_f}\det K_\alpha$, so that $M$ is invertible if and only if $K_\alpha$ is invertible. It follows, in particular, that the use of sufficiently accurate transfer operators, in the sense that $VU$ is sufficiently close to $I_c$, ensures the invertibility of $M$ whenever $A_c$ is invertible. (In the case $VU=I_c$ we have $K_\alpha = \alpha^{-1}A_c$, and~\eqref{eq:Minv_general} reduces to~\eqref{eq:Minv}.) The setting~\eqref{eq:VU_identity} is nevertheless preferable: whereas the matrix $K_\alpha$ in~\eqref{eq:Minv_general} depends on $\alpha$, and must therefore be re-assembled and re-factored for each value of $\alpha$ considered, the factorization of $A_c$ required by~\eqref{eq:Minv} is independent of $\alpha$.
\end{remark}

\begin{remark}\label{rem:alpha}
  The parameter $\alpha\neq0$ in~\eqref{eq:M} prescribes the action of the preconditioner on the complement $\operatorname{Ker}(V)$ of the coarse subspace, which, in view of~\eqref{eq:Minv}, is given by multiplication by $\alpha^{-1}$. In practice we recommend the value $\alpha=1$, which is used in what follows unless otherwise indicated. We note, however, that once the LU factors of $A_c$ and the transfer operators $U$ and $V$ are available, the expression~\eqref{eq:Minv} can be evaluated for any number of values of $\alpha$ at essentially no additional cost, which enables inexpensive optimization with respect to this parameter.
\end{remark}

The setup and application stages of the resulting preconditioner are summarized in Algorithm~\ref{alg:precond}. The setup stage requires $\mathcal{O}(n_c^3)$ operations for the LU factorization of $A_c$ (and $\mathcal{O}(n_c^2)$ RP kernel evaluations for its assembly), while each application requires $\mathcal{O}(n_c^2)$ operations for the triangular solves together with $\mathcal{O}(n_fN_c^2)$ operations for the applications of the block-diagonal transfer operators $U$ and $V$.

\begin{algorithm}[htbp]
  \caption{Two-level preconditioner: setup and application of $M^{-1}$ under~\eqref{eq:VU_identity}.}\label{alg:precond}
  \KwIn{Coarse and fine patches $\mathcal{Q}_c$, $\mathcal{Q}_f$; parameter $\alpha\neq0$}
  \tcp{Setup stage (performed once)}
  Assemble the dense coarse RP matrix $A_c\in\C^{n_c\times n_c}$\;
  Compute and store the LU factorization of $A_c$\;
  \For{each distinct split pair $(n_u,n_v)$}{
    Build the interpolation block $U_{(n_u,n_v)}$ and compute and store the Cholesky factorization of $U_{(n_u,n_v)}^*U_{(n_u,n_v)}$\;
  }
  \tcp{Application stage: given $x\in\mathcal{P}_f$, return $M^{-1}x$}
  $z\leftarrow Vx$ \tcp*{blockwise, using~\eqref{eq:V_blocks}}
  Solve $A_cw = z$ using the stored LU factors\;
  \Return{$Uw + \alpha^{-1}(x - Uz)$}\;
\end{algorithm}

\subsection{Localized preconditioning}\label{sec:loc_prec} In many configurations of practical interest the multiple-scattering processes responsible for large iteration counts are concentrated in certain portions of the scatterer, such as a cavity or an engine inlet, or a number of separate components in a multi-component scattering system. In such cases the two-level construction may be applied separately to each one of a number of \emph{subscatterers}. In detail, we consider a decomposition
\begin{equation}\label{eq:subscatterers}
  \Gamma = \bigcup_{\sigma=1}^{J}\Gamma^{(\sigma)}
\end{equation}
of the scattering surface into non-overlapping subscatterers $\Gamma^{(\sigma)}$, each one of which is a union of coarse patches $\Gamma_c^j$ (and, thus, of the corresponding fine patches). Denoting by $\mathcal{P}_{f,\sigma}$ and $\mathcal{P}_{c,\sigma}$ the spaces of grid functions on the fine and coarse grid points contained in $\Gamma^{(\sigma)}$, of dimensions $n_{f,\sigma}$ and $n_{c,\sigma}$, respectively, we introduce the restriction and extension operators
\begin{equation}\label{eq:restriction}
  R_\sigma:\mathcal{P}_f\to\mathcal{P}_{f,\sigma}, \qquad E_\sigma:\mathcal{P}_{f,\sigma}\to\mathcal{P}_f, \qquad R_\sigma E_\sigma = I_{f,\sigma},
\end{equation}
where $R_\sigma$ restricts a fine-grid function to the degrees of freedom on $\Gamma^{(\sigma)}$ and $E_\sigma$ extends a grid function on $\Gamma^{(\sigma)}$ by zero to the complete fine grid. The diagonal block $R_\sigma A_fE_\sigma$ of $A_f$ accounts for all interactions of the subscatterer $\Gamma^{(\sigma)}$ with itself, and its coarse-grid counterpart is the diagonal block $A_{c,\sigma}\in\C^{n_{c,\sigma}\times n_{c,\sigma}}$ of $A_c$ associated with $\Gamma^{(\sigma)}$---that is, the coarse RP matrix of $\Gamma^{(\sigma)}$ considered on its own. Since $U$ and $V$ are block diagonal with respect to coarse patches, their restrictions $U_\sigma$ and $V_\sigma$ to the coarse patches contained in $\Gamma^{(\sigma)}$ satisfy $V_\sigma U_\sigma = I_{c,\sigma}$, and, applying the construction above to each subscatterer, we obtain the subscatterer preconditioners
\begin{equation}\label{eq:Ms_inv}
  M_\sigma^{-1} = U_\sigma A_{c,\sigma}^{-1}V_\sigma + \alpha^{-1}(I_{f,\sigma}-U_\sigma V_\sigma).
\end{equation}
Then, given a subset $\mathcal{T}\subseteq\{1,\dots,J\}$ of subscatterers selected for preconditioning, the localized preconditioner on the complete fine-grid space is defined by
\begin{equation}\label{eq:Pt}
  P_{\mathcal{T}} = I_f + \sum_{\sigma\in\mathcal{T}}E_\sigma\left(M_\sigma^{-1}-I_{f,\sigma}\right)R_\sigma.
\end{equation}
Since the subscatterers do not overlap, $P_{\mathcal{T}}$ is a block-diagonal matrix which acts as $M_\sigma^{-1}$ on grid functions supported on $\Gamma^{(\sigma)}$, $\sigma\in\mathcal{T}$, and as the identity on the remaining degrees of freedom; in particular, $P_{\mathcal{T}}$ does not require a coarse discretization, a coarse matrix, or a coarse solve for the subscatterers not contained in $\mathcal{T}$. The setup cost, in turn, is reduced from $\mathcal{O}(n_c^3)$ to $\mathcal{O}\big(\sum_{\sigma\in\mathcal{T}}n_{c,\sigma}^3\big)$ operations. (For $J=1$ and $\mathcal{T}=\{1\}$ the global preconditioner $M^{-1}$ is recovered.) It is important to note that localization of the preconditioner does not amount to localization of the scattering problem itself: the matrix-vector products $A_fx$ continue to be evaluated by means of the IFGF/RP algorithm over the complete scatterer, and they therefore account for all interactions between distinct subscatterers. Only the approximate inverse used for preconditioning is localized. 

%Strategies for the selection of the set $\mathcal{T}$ of subscatterers to be preconditioned are discussed in Section~\ref{sec:partial}.

% %---------------------------------------------------------------------
% \subsection{Partial preconditioning}\label{sec:partial}
% % TODO

% %---------------------------------------------------------------------
% \subsection{Numerical theory of the preconditioner}\label{sec:theory}
% % TODO

%=====================================================================
\section{Numerical results}\label{sec:numerics}
This section presents numerical results for the two-level preconditioner of Section~\ref{sec:precond}. Throughout this section we use $L_c = 3$, $N_c = 10$, and $\alpha = 1$, and the coarse matrix and its LU factors are computed and stored in single precision. With the exception of Section~\ref{sec:num_accuracy} the fine mesh values $L_f = 1$, and $N_f = 10$ are used.

This section proceeds as follows: Section~\ref{sec:num_trapping} characterizes its performance on a sphere, an elliptic cavity and an engine nacelle, and Section~\ref{sec:num_accuracy} shows that it enables high-accuracy solutions without a growth in iteration counts. In Section~\ref{sec:num_eigen} an application of the preconditioner to the computation of scattering poles and eigenfunctions of an engine nacelle is given, where the preconditioner is shown to remain effective even at complex frequencies and near resonance. Section~\ref{sec:num_partial} demonstrates the effectiveness of the localized preconditioner of Section~\ref{sec:loc_prec} by applying it to scattering by a complete aircraft, with only its two nacelles preconditioned. Finally, Section~\ref{sec:num_time} combines the localized preconditioner with a frequency-time hybrid formulation to simulate a pulse incident on the same aircraft in the time domain.

\subsection{Characterization of the preconditioner: scattering by trapping obstacles}\label{sec:num_trapping}
% DRAFT (Claude, 2026-12-10). Numbers from ThreeDResonances/Paper_Experiements/preconditioner/Trapping_Test.cpp,
% built with USE_FLOAT_PRECON=ON (build_float), SLURM jobs 16764--16779 (job list
% /scratch/msantana/TrappingTest/float_rerun_jobs.txt, HDF5 in /scratch/msantana/TrappingTest/<jobid>/).
% IFGF levels not tuned: MAX_ELEMS_LEAF = 50. The double-precision rerun (jobs 16733--16748) gave identical
% iteration counts, with preconditioner setup times 1.2--2.1 times larger. The box-with-cavity runs are omitted here.

% Version 2: Fix Nacelle size :)

% VERSION 2 to fix and rerun Make sure that the sizes of the scatteres actually correspond to the sizes in WL. 

% Version 2 decide on a name and fix it for complex resonances
\begin{figure}[tb]
  \centering
  \begin{subfigure}[b]{0.161\textwidth}
    \includegraphics[width=\linewidth]{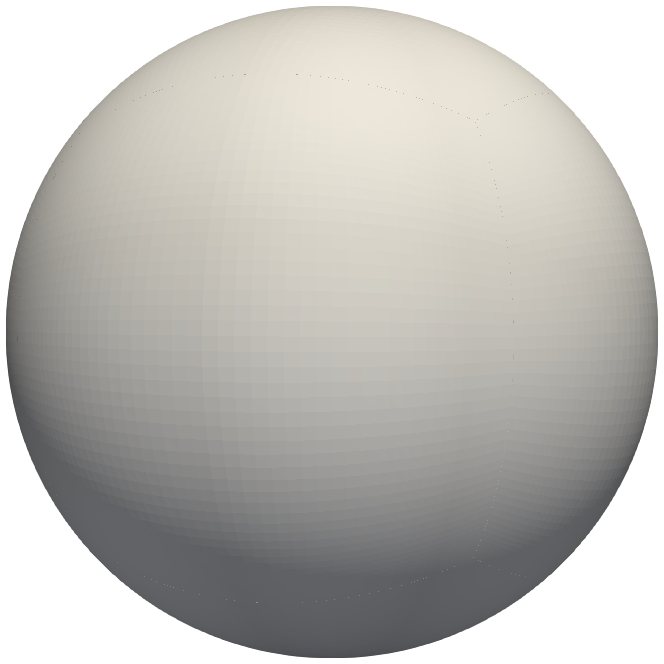}
    \caption{}\label{fig:trapping_sphere}
  \end{subfigure}\hfill
  \begin{subfigure}[b]{0.164\textwidth}
    \includegraphics[width=\linewidth]{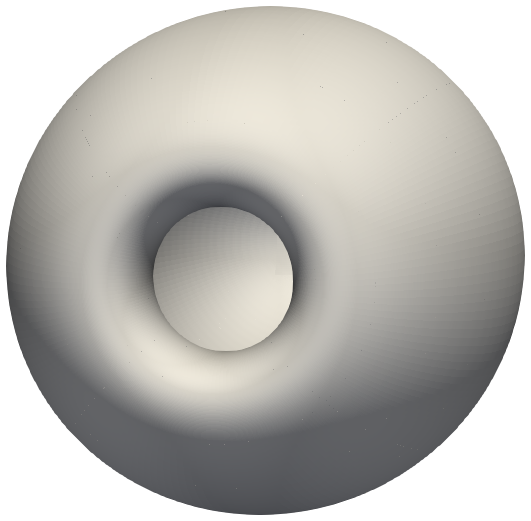}
    \caption{}\label{fig:trapping_cavity_front}
  \end{subfigure}\hfill
  \begin{subfigure}[b]{0.280\textwidth}
    \includegraphics[width=\linewidth]{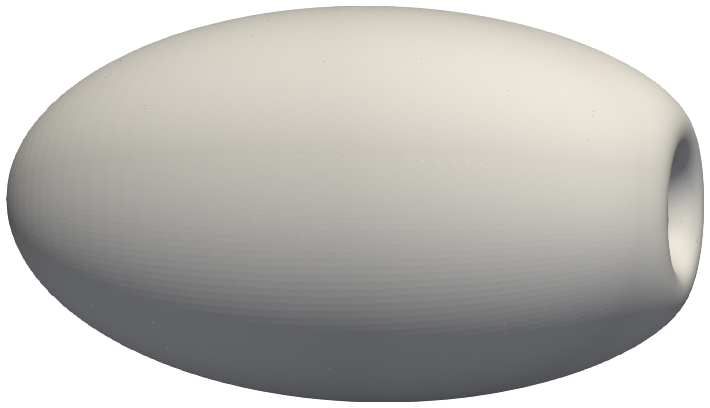}
    \caption{}\label{fig:trapping_cavity_side}
  \end{subfigure}\hfill
  \begin{subfigure}[b]{0.184\textwidth}
    \includegraphics[width=\linewidth]{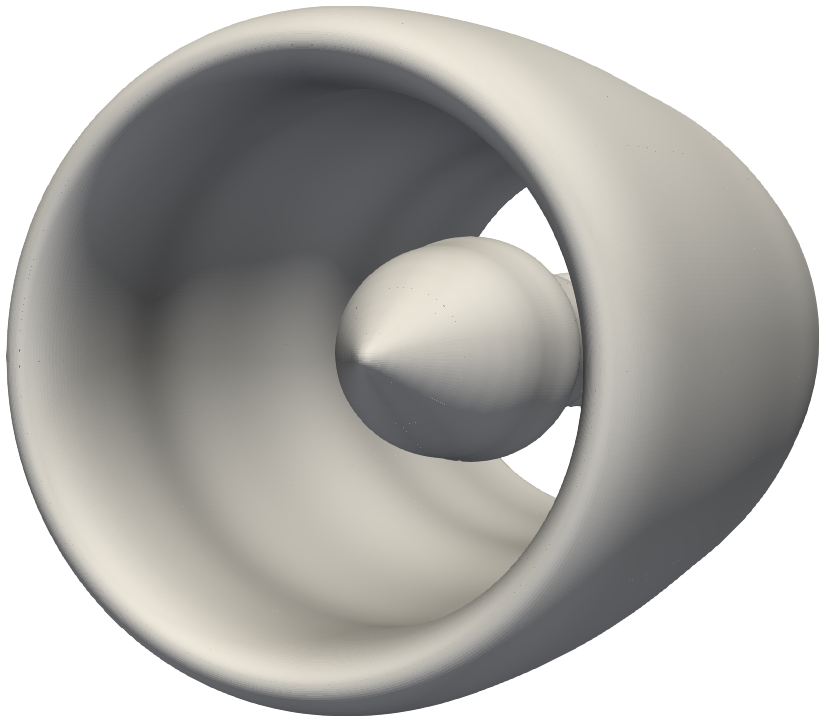}
    \caption{}\label{fig:trapping_nacelle_front}
  \end{subfigure}\hfill
  \begin{subfigure}[b]{0.171\textwidth}
    \includegraphics[width=\linewidth]{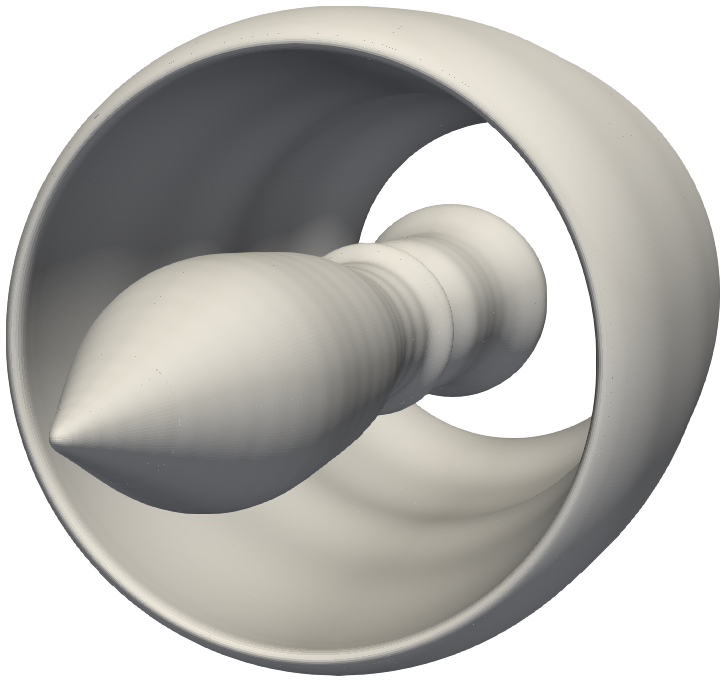}
    \caption{}\label{fig:trapping_nacelle_back}
  \end{subfigure}
  \caption{Scatterers used in Table~\ref{tab:trapping_its}: (a)~sphere; (b), (c)~elliptic cavity, front and side views; (d), (e)~nacelle, front and back views.}
  \label{fig:trapping_scatterers}
\end{figure}

This section characterizes the two-level preconditioner on three scatterers displayed in Figure~\ref{fig:trapping_scatterers} namely a sphere, which is non-trapping and used here for reference, an elliptic cavity built by revolving the 2D cavity domain in~\cite[Sec. 15]{galkowski2025helmholtz}; and the engine nacelle like scatterer from~\cite{JimenezBauingerBruno}. For this example each scatterer is considered at sizes of $15$, $20$, $25$ and $30$ wavelengths and is illuminated by plane waves and random incident fields at both real and complex frequencies. The use of random incident fields and complex frequencies is motivated by their use in the computation of complex resonances~\cite{bruno2026aaa,beyn2012integral,steinbach2017combined}, and as demonstrated in this section make the problem considerably harder to solve by iterative solvers. (See Section~\ref{sec:num_eigen} for an application of the preconditioner to the computation of complex resonances).

For the tests the elliptic cavity is illuminated by a plane wave that travels into its opening at an angle of $45^\circ$ to the axis of the cavity, and the nacelle by a plane wave that travels into its inlet at an angle of $15^\circ$ to the axis of the nacelle. In addition to the plane-wave right-hand sides we consider a random right-hand side, whose real and imaginary parts are drawn independently from the standard normal distribution at each fine-grid point. Every system is solved both at the real wavenumber $k$ and at the complex wavenumber $k-0.1\ii$. The IFGF interpolation orders are $(P_s,P_{\mathrm{ang}})=(3,5)$. GMRES is run without restarts to a relative residual of $10^{-3}$. All computations use 128 MPI ranks, one per core, on a single node.

\begin{table}[tb]
  \centering
  \footnotesize
  \setlength{\tabcolsep}{4pt}
  \begin{tabular}{rrrrrrrrrrr}
    \toprule
    & & & & \multicolumn{4}{c}{GMRES iterations} & \multicolumn{3}{c}{Timings (s)} \\
    \cmidrule(lr){5-8} \cmidrule(lr){9-11}
    & & & & \multicolumn{2}{c}{Plane wave} & \multicolumn{2}{c}{Random} & & \multicolumn{2}{c}{Per iteration} \\
    \cmidrule(lr){5-6} \cmidrule(lr){7-8} \cmidrule(lr){10-11}
    Size (wl) & $k$ & $n_f$ & $n_c$ & Unprec. & Prec. & Unprec. & Prec. & Setup & Unprec. & Prec. \\
    \midrule
    \multicolumn{11}{l}{\emph{Sphere}} \\
    15 & 47.12 & 93\,600  & 12\,000 & 11/11 & 5/5 & 15/15 & 7/7 & 3/3   & 0.25/0.25 & 0.27/0.27 \\
    20 & 62.83 & 172\,800 & 38\,400 & 12/12 & 2/2 & 16/16 & 6/6 & 28/27 & 0.40/0.40 & 0.49/0.49 \\
    25 & 78.54 & 345\,600 & 38\,400 & 12/13 & 3/3 & 17/17 & 6/6 & 27/27 & 0.72/0.71 & 0.78/0.79 \\
    30 & 94.25 & 374\,400 & 48\,000 & 13/13 & 6/6 & 18/18 & 8/8 & 48/47 & 1.11/1.11 & 1.26/1.25 \\
    \midrule
    \multicolumn{11}{l}{\emph{Elliptic cavity}} \\
    15 & 17.14 & 60\,000  & 14\,600 & 98/129  & 3/3 & 117/177 & 6/6 & 6/6   & 0.12/0.12 & 0.19/0.19 \\
    20 & 22.85 & 103\,700 & 20\,600 & 120/246 & 4/4 & 211/333 & 6/6 & 9/10  & 0.30/0.30 & 0.36/0.36 \\
    25 & 28.56 & 162\,900 & 23\,300 & 113/413 & 3/3 & 461/580 & 7/7 & 11/13 & 0.50/0.50 & 0.59/0.59 \\
    30 & 34.27 & 206\,900 & 31\,300 & 185/559 & 4/4 & 343/758 & 7/7 & 20/19 & 0.61/0.61 & 0.75/0.75 \\
    \midrule
    \multicolumn{11}{l}{\emph{Nacelle}} \\
    15 & 15 & 93\,200  & 13\,400 & 66/243  & 4/4 & 96/264  & 6/6 & 6/5   & 0.26/0.26 & 0.32/0.32 \\
    20 & 20 & 146\,200 & 24\,400 & 89/404  & 5/6 & 163/526 & 7/8 & 12/15 & 0.51/0.51 & 0.58/0.58 \\
    25 & 25 & 184\,900 & 42\,000 & 80/564  & 3/4 & 146/638 & 7/7 & 36/36 & 0.59/0.59 & 0.69/0.68 \\
    30 & 30 & 363\,600 & 49\,400 & 159/761 & 4/4 & 247/887 & 6/7 & 54/53 & 1.33/1.33 & 1.50/1.49 \\
    \bottomrule
  \end{tabular}
  \caption{GMRES iterations and timings for the scatterers of Figure~\ref{fig:trapping_scatterers}, without (Unprec.) and with (Prec.) the two-level preconditioner, for plane-wave and random right-hand sides. Each entry gives the value at the real wavenumber $k$ and at $k-0.1\ii$, separated by a slash. $n_f$ and $n_c$: numbers of fine and coarse unknowns. Setup: initialization of the coarse discretization, assembly and LU factorization of the coarse matrix, and construction of the transfer operators. Per iteration: average wall time of a GMRES iteration over the plane-wave and random solves, including the application of the preconditioner in the preconditioned case. All runs use 128 cores on a single node.}
  \label{tab:trapping_its}
\end{table}

The results are summarized in Table~\ref{tab:trapping_its}. For the sphere, unpreconditioned GMRES requires only 11--18 iterations at every size, and these counts are unaffected by the shift to $k-0.1\ii$. For the two trapping obstacles, in contrast, the unpreconditioned iteration counts are large, and they generally increase with the size of the obstacle. The random right-hand side, which excites all modes of the obstacle, requires more iterations than the plane wave in every case. The shift to $k-0.1\ii$ increases the counts much further, to as many as 559 (elliptic cavity) and 761 (nacelle) iterations for plane-wave incidence, and 758 and 887 iterations for the random right-hand side.

With the preconditioner, GMRES converges in 2 to 8 iterations in every case, independently of the obstacle, its size, the right-hand side and the imaginary part of the wavenumber. For the nacelle at 30 wavelengths and $k-0.1\ii$, for example, the preconditioner reduces the iteration count from 761 to 4 for plane-wave incidence, and from 887 to 7 for the random right-hand side. The cost of each preconditioned iteration exceeds that of an unpreconditioned iteration by 8--58\%, and in most cases by 13--23\%. The setup of the preconditioner takes at most 54 seconds, which is the time of at most about 70 unpreconditioned iterations. For the trapping obstacles the setup cost is therefore recovered within a single solve: in the case of the nacelle example above, the preconditioned plane-wave solve takes about one minute, including setup, against approximately 17 minutes for the unpreconditioned solve. As expected for the sphere, on the other hand, the unpreconditioned iteration counts are already small, and the setup cost of the preconditioner outweighs its benefits. 

In all these results demonstrate that the proposed preconditioner reduces the iteration count required to solve scattering problems to a small number, even for highly trapping obstacles, random incident fields, and complex wavenumbers. For these ill-conditioned problems, the preconditioner also yields substantial savings in wall-clock time. As will be demonstrated in Section~\ref{sec:num_partial} these savings are even more pronounced when trapping is localized to a small portion of the scatterer.

\subsection{High-accuracy examples}\label{sec:num_accuracy}
% DRAFT (Claude, 2026-12-29). Numbers from the HighOrderDiag run diag18b (SLURM job 18005, alpha=1) in
% ThreeDResonances/SLURM/claude_tuning, regenerated elliptic-cavity geometry. IFGF-floor evidence: diag13-15.
% (alpha=0.3 run diag17a, job 16400: same errors, 18-20 iterations.)

This section demonstrates that, with the coarse discretization held fixed, the two-level preconditioner enables highly accurate solutions of~\eqref{eq:cfie} for trapping obstacles while maintaining nearly constant iteration counts as the fine mesh is refined. We consider the elliptic cavity displayed in Figure~\ref{fig:trapping_scatterers} panels (b) and (c), of length $30\lambda$ ($k=34.27$), illuminated by a plane wave tilted about $27^\circ$ to the axis of the cavity. The preconditioner uses $L_c=3$, $N_c=10$ and $\alpha=1$; the fine discretizations use $L_f\in\{1,0.75,0.5,0.25\}$ and $N_f\in\{6,8,10\}$, the IFGF interpolation orders $(P_s,P_{\mathrm{ang}})=(8,10)$, and a GMRES tolerance of $10^{-8}$. Errors are measured relative to a reference solution with $L_f=0.125$ and $N_f=12$ ($15\,156\,432$ unknowns), obtained with IFGF interpolation orders $(9,10)$ and a GMRES tolerance of $10^{-10}$. For both the fine and the reference discretizations the near-singular threshold of Section~\ref{sec:rp} is set to $\eta=0.5$, while the coarse discretization uses the value $\eta=0.15$. Relative errors are reported for the density $\varphi_f$ in the $L^2$ and $L^\infty$ norms, and for the far field in the $L^2$ norm.

\begin{table}[tb]
  \centering
  \small
  \begin{tabular}{rrrrrrr}
    \hline
    $L_f$ & $N_f$ & Unknowns & GMRES its. & Density rel.\ $L^2$ & Density rel.\ $L^\infty$ & Far field rel.\ $L^2$ \\
    \hline
    1 & 6 & 74\,484 & 15 & $4.9\times10^{-3}$ & $4.1\times10^{-3}$ & $1.3\times10^{-3}$ \\
    1 & 8 & 132\,416 & 16 & $4.1\times10^{-4}$ & $2.7\times10^{-4}$ & $1.0\times10^{-4}$ \\
    1 & 10 & 206\,900 & 16 & $2.8\times10^{-5}$ & $2.0\times10^{-5}$ & $7.3\times10^{-6}$ \\
    \hline
    0.75 & 6 & 133\,776 & 16 & $1.7\times10^{-3}$ & $1.3\times10^{-3}$ & $6.6\times10^{-4}$ \\
    0.75 & 8 & 237\,824 & 16 & $6.5\times10^{-5}$ & $4.6\times10^{-5}$ & $2.5\times10^{-5}$ \\
    0.75 & 10 & 371\,600 & 16 & $2.4\times10^{-6}$ & $8.2\times10^{-6}$ & $7.9\times10^{-7}$ \\
    \hline
    0.5 & 6 & 281\,376 & 16 & $1.0\times10^{-4}$ & $1.2\times10^{-4}$ & $2.2\times10^{-5}$ \\
    0.5 & 8 & 500\,224 & 16 & $2.9\times10^{-6}$ & $1.0\times10^{-5}$ & $6.1\times10^{-7}$ \\
    0.5 & 10 & 781\,600 & 16 & $1.7\times10^{-6}$ & $6.6\times10^{-6}$ & $2.8\times10^{-7}$ \\
    \hline
    0.25 & 6 & 1\,004\,256 & 16 & $5.9\times10^{-6}$ & $1.1\times10^{-4}$ & $1.5\times10^{-6}$ \\
    0.25 & 8 & 1\,785\,344 & 16 & $1.1\times10^{-6}$ & $6.5\times10^{-6}$ & $1.9\times10^{-7}$ \\
    0.25 & 10 & 2\,789\,600 & 16 & $1.0\times10^{-6}$ & $5.8\times10^{-6}$ & $1.4\times10^{-7}$ \\
    \hline
  \end{tabular}
  \caption{Elliptic cavity: fine patch size $L_f$ (in wavelengths), grid size $N_f\times N_f$ per fine patch, number of unknowns, GMRES iterations, and errors relative to the reference solution.}
  \label{tab:high_accuracy}
\end{table}

The results in Table~\ref{tab:high_accuracy} show that the number of GMRES iterations is essentially independent of the fine discretization. While the number of unknowns increases by a factor of more than 35 and the errors decrease by more than three orders of magnitude the number of GMRES iterations remains between 15 and 16. For the finest discretizations the density errors level off at approximately $10^{-6}$ in $L^2$ and $6\times10^{-6}$ in $L^\infty$.
%for now, this level is most likely limited by the accuracy of the IFGF interpolation, rather than by the discretization or the preconditioner.

\subsection{Eigenfunction computation}\label{sec:num_eigen}
% DRAFT (Claude, 2026-12-08). Numbers from the ScatPoleComp run SLURM job 16402 (double-layer complex-k fix),
% /scratch/msantana/PreconditionerResults/eigenfunc_h5s/Nacelle_ipm_test_49p75_50_depth0p1_float_leaf50_HHfix.h5.
% 256 MPI ranks on 2 nodes. Pole plot: ThreeDResonances/Paper_Experiements/visualization/nacelle_poles.m.
% Eigendensities: Visedens; 3D eigenfunctions: Visefield3D (/scratch/msantana/PreconditionerResults/EigenFields3D).

% Version 2: Can this cost be made lower using the inner and outer iteration thing we considered

% Version 2: (Maybe) Put an appendix with the false poles thing. Or use AI to prove it

% Version 2: Should we get rid of the fixed margin thing?
In this section we use the preconditioner to compute scattering resonances of the nacelle shown in  Figure~\ref{fig:trapping_scatterers} panels (d) and (e). The computation of scattering resonances is a natural application of the two-level preconditioner as it requires the solution of hundreds of linear systems at complex wavenumbers illuminated by random incident fields. As shown in Section~\ref{sec:num_trapping}, these are precisely the conditions under which unpreconditioned GMRES performs worst. In this section we use the preconditioner to compute the resonances of the nacelle at approximately 52 wavelengths, together with the corresponding eigendensities and eigenfunctions.

The scattering poles or resonances of a scatterer $\Gamma$ are the values of $k$ in the lower half plane $\operatorname{Im}k<0$ at which the inverse of the operator $D_{k}$ in~\eqref{eq:bio} (equivalently $S_k$ in~\eqref{eq:bio}), continued meromorphically in $k$, has a pole~\cite[Sec. 9.7]{taylorbook}. Equivalently, are the poles of the inverse of the operator $A_{k,\gamma}$ in~\eqref{eq:cfie}, provided $\gamma$ is chosen such that $\operatorname{Re}k\gamma < 0$~\cite[App. A]{bruno2026fthss}. At each such pole $k_*$ there is a nonzero density $\varphi_*$, called an eigendensity, satisfying $A_{k_*,\gamma}\varphi_*=0$; the corresponding field $u_*$ given by~\eqref{eq:cfie_rep} is called an eigenfunction. Choosing $\gamma$ with $\operatorname{Re}k\gamma<0$, however, can make the problem more difficult to solve by iterative solvers and decrease the accuracy~\cite{marburg2016burton}, and so in this section we use $\gamma = k$, so that the eigendensities satisfy $A_{k_*,k_*}\varphi_*=0$. While in theory this choice could result in spurious complex resonances, extensive numerical tests in 2D using the scattering pole computation method~\cite{bruno2026aaa} suggest that these do not appear. (By contrast, we have observed that choosing $\gamma = r$ for some fixed $k$-independent real number $r$ satisfying $\operatorname{Re}k\gamma<0$ leads to the appearance of many false poles.)

Numerically, the scattering poles are approximated by the values of $k$ at which the fine-grid matrix $A_f=A_f(k)$ of~\eqref{eq:linear_systems} is singular. For complex $k$, $A_f(k)$ is discretized, and the preconditioner $M^{-1}$ of Section~\ref{sec:precond} is constructed, exactly as for real $k$. Following~\cite{bruno2026aaa}, initial approximations of the poles are obtained by rational approximation of the solution as a function of $k$. The system $A_f(k)\varphi_f(k)=f_f$, with a fixed random right-hand side $f_f$ that excites all modes of the obstacle, is solved at points along the boundary of a box in the complex $k$ plane, and the vector-valued function $k\mapsto\varphi_f(k)$ is then scalarized by multiplication from the left by random Gaussian vectors. Whereas~\cite{bruno2026aaa} uses a single random left vector, we use 20, in the
spirit of the sketching approach of~\cite{guttel2024randomized}. The poles of the
resulting vector-valued function, which generically coincide with those of
$A_f^{-1}$, are then approximated by applying the set-valued AAA
algorithm~\cite{lietaert2022aaasv} to its sampled values. We have observed that this gives more accurate pole approximations in the low-accuracy regime considered here, in which the solutions $\varphi_f(k)$ are only computed to a relative accuracy of $10^{-5}$ and the AAA tolerance is correspondingly large. The poles of the rational approximant inside the box are then used as initial guesses. 

Each initial guess is refined by the secant method applied to the scalar function $g(k)=1/(u^*A_f(k)^{-1}v)$, where $u$ and $v$ are fixed random vectors. A guess is rejected if the secant iteration leaves the box (enlarged by a fixed margin) or fails to converge. Finally, at each refined pole $k_*$ the eigendensity is computed by the inverse power iteration $x_{j+1}=A_f(k_*)^{-1}x_j/\|A_f(k_*)^{-1}x_j\|$. Every one of these solves is performed by GMRES preconditioned by $M^{-1}$, which is rebuilt at each new value of $k$ but reused in all inverse power iterations at a given pole $k_*$.

We apply this procedure to the scattering poles of the nacelle in the box $\{k: 49.75\le\operatorname{Re}k\le50,\ -0.1\le\operatorname{Im}k\le0\}$. The surface uses the $k = 50$ discretization throughout which yields $n_f = 721\,700$ and $n_c = 160\,600$. The IFGF interpolation orders are $(P_s,P_{\mathrm{ang}})=(6,8)$, and GMRES is run to a relative residual of $10^{-5}$. The rational approximation uses 196 points equispaced on the boundary of the box and a AAA tolerance of $10^{-4}$, and it yields 39 initial guesses inside the box. The secant iteration uses a tolerance of $10^{-3}$ and a margin of $0.1$: of the 39 guesses, 28 are accepted, all after a single secant iteration, and the 11 rejected guesses all have large AAA residuals. The inverse power iteration uses a tolerance of $10^{-4}$ and at most four iterations; it converged after one iteration for 21 of the poles, after two for 4, and after three for 3.

\begin{figure}[tb]
  \centering
  \includegraphics[width=0.6\textwidth]{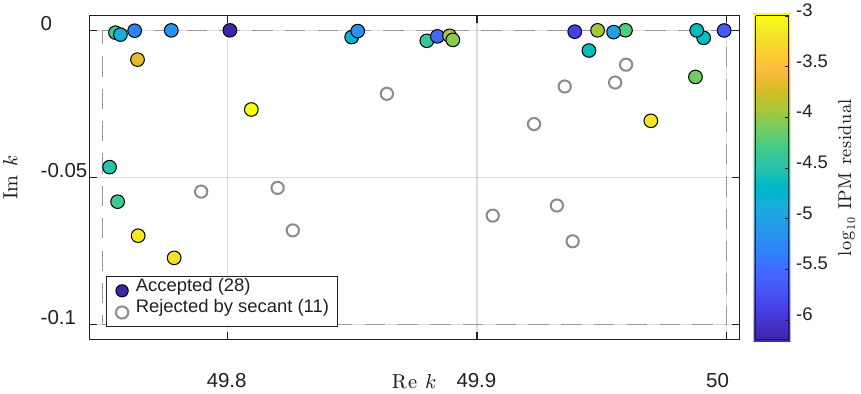}
  \caption{Scattering poles of the nacelle in the box $[49.75,50]\times[-0.1,0]$ (dashed). Filled markers: the 28 poles accepted after the secant and inverse power stages, coloured by the $\log_{10}$ of the relative eigenpair residual. Open markers: the 11 AAA poles rejected by the secant stage.}
  \label{fig:nacelle_poles}
\end{figure}

\begin{figure}[tb]
    \centering
    \includegraphics[width=\linewidth]{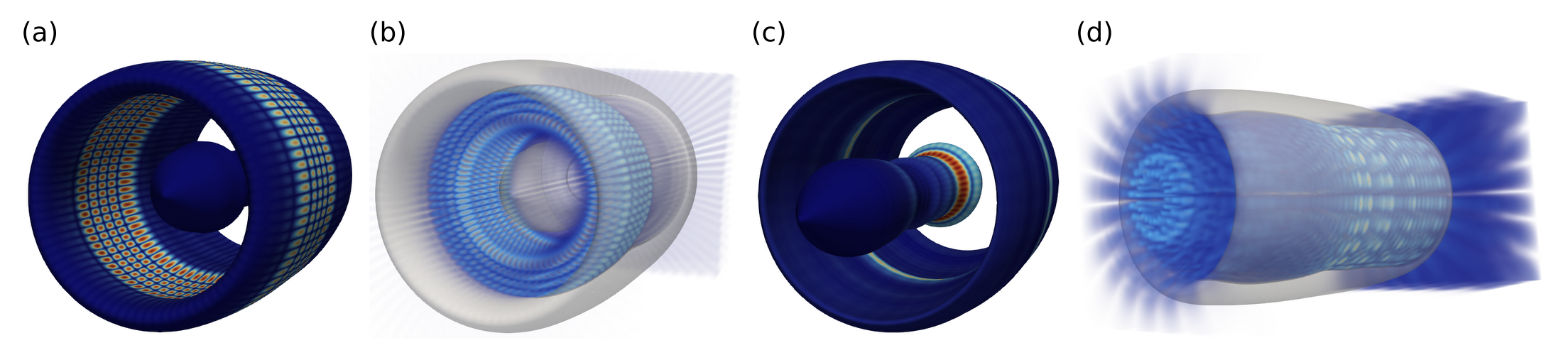}
    \caption{Eigen densities and eigen functions for two scattering poles of the Nacelle. For the computed scatting pole at $k = 49.9391 - 0.00046i$ the density eigendensity is shown in panel $a$ and eignefunction in $b$. Similarly for the computed pole at $k =  49.7643 - 0.06985i$  the eigendensity is shown in panel $c$ and the corresponding eigendensity is shown in panel $d$.}
    \label{fig:eigendensities}
\end{figure}

The computed poles are shown in Figure~\ref{fig:nacelle_poles}, and two eigendensities and eigenfunctions are displayed in Figure~\ref{fig:eigendensities}. The quality of each computed eigenpair $(k_*,\varphi_*)$ is measured by the relative residual $\|A_f(k_*)\varphi_*\|/\|\varphi_*\|$. Over the 28 accepted poles the mean relative residual is $1.5\times10^{-4}$, with a minimum of $6.5\times10^{-7}$ and a maximum of $1.0\times10^{-3}$ (median $3.8\times10^{-5}$). The smallest residuals are attained by the poles closest to the real axis.

The preconditioned GMRES iteration counts for the AAA, secant and inverse power solves are listed in Table~\ref{tab:eigen_gmres}. Although the nacelle here is considerably larger than in Section~\ref{sec:num_trapping}, the iteration counts remain small throughout: between 12 and 18 on the boundary of the box, and at most 35 for the secant and inverse power solves, which are carried out at (or very near) poles of $A_f(k)^{-1}$, where the system is nearly singular. The full computation took 95.8 hours on 256 cores and comprised 398 linear solves and 360 preconditioner constructions. On average, the construction of a preconditioner took 12.1 minutes (between 11.9 and 13.1 minutes), almost all of which (11.8 minutes) was spent on the LU factorization of the coarse matrix, with 22 seconds spent on its assembly. The preconditioner construction therefore accounts for approximately 73 of the 95.8 hours.

\begin{table}[tb]
  \centering
  \small
  \begin{tabular}{lrrrr}
    \toprule
    & & \multicolumn{3}{c}{GMRES iterations} \\
    \cmidrule(lr){3-5}
    Stage & Solves & Mean & Min & Max \\
    \midrule
    AAA (box boundary)   & 196 & 13.1 & 12 & 18 \\
    Secant refinement    & 136 & 17.6 & 12 & 35 \\
    Inverse power method &  66 & 22.1 & 13 & 35 \\
    \bottomrule
  \end{tabular}
  \caption{Nacelle scattering poles: GMRES iteration counts per linear solve
    with the two-level preconditioner, for each stage of the pole computation.}
  \label{tab:eigen_gmres}
\end{table}

\subsection{Partial preconditioning}\label{sec:num_partial}
% DRAFT (Claude, 2026-12-02). Numbers from the PlanePartial_k* sweep (SLURM jobs 15990--16002) of
% ThreeDResonances/Paper_Experiements/preconditioner/plane_iter_compare.cpp; HDF5 and timing files in
% /scratch/msantana/PreconditionerResults/Airplane/. 256 MPI ranks on 2 nodes.
% Tables generated by ThreeDResonances/Paper_Experiements/visualization/plane_iter_compare.m
% (k = 25.4 left out: its file predates the sweep and was run with IFGF level tuning).

% Version 2: Fix Nacelle size :)
% Version 2: In reality we would store the krylov subspace in single precision.
% Version 2: Something funny is happening at 40.4
\begin{figure}[tb]
  \centering
  % Placeholder: replace with \includegraphics of the aircraft with nacelles.
   \includegraphics[width=\textwidth]{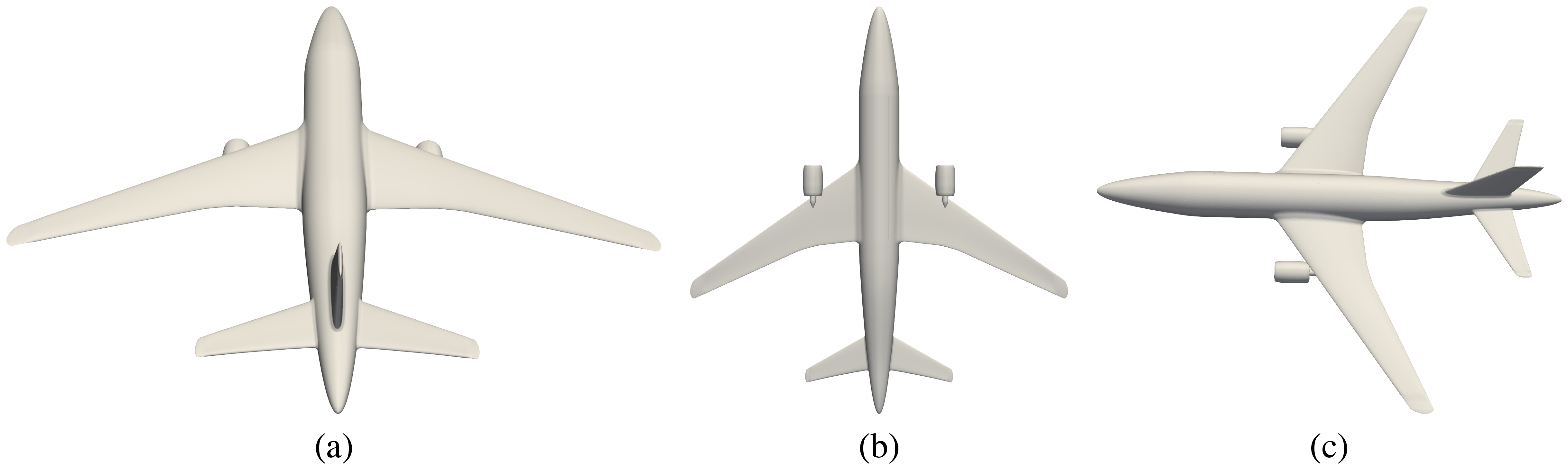}
  \caption{Top (a), bottom (b), and side (c), views of the aircraft-like scatterer with two engine nacelles used in Section~\ref{sec:num_partial}.}
  \label{fig:plane_geometry}
\end{figure}
In this section we demonstrate the effectiveness of the localized preconditioner~\eqref{eq:Pt} by applying it to an aircraft-like scatterer with two engine nacelles (Figure~\ref{fig:plane_geometry}). To do so the aircraft is illuminated by an obliquely incident plane wave, at thirteen wavenumbers in the range $20.8\le k\le48.8$. The fuselage lies along the $x$ axis with the nose at $x=0$, and the plane wave arrives from ahead of the aircraft, inclined by $30^\circ$ from the fuselage axis in both the $xy$ and the $xz$ planes. As displayed in Table~\ref{tab:plane_sizes}, over this range the aircraft spans approximately 210 to 490 wavelengths with  each nacelle approximately 21 to 49 wavelengths. Both nacelles are rigid translations of the nacelle show in Figures~\ref{fig:trapping_nacelle_front} and ~\ref{fig:trapping_nacelle_back}. GMRES is run to a relative residual of $10^{-4}$, with IFGF interpolation orders $(P_s,P_{\mathrm{ang}})=(3,5)$ in each case. The set $\mathcal{T}$ contains only the two nacelles, which carry 5--7\% of the unknowns. Since the second nacelle is a rigid translation of the first, a single coarse matrix is assembled, factored and used for both, and $P_{\mathcal{T}}$ acts as the identity on the rest of the aircraft. We compare against unpreconditioned GMRES, both without restarts and restarted every 50 iterations (with at most 1000 iterations). We also report unpreconditioned GMRES for the same aircraft with the nacelles removed, which indicates the iteration count in the absence of trapping. All runs use 256 MPI ranks, one per core, on two nodes with 128 cores each.

\begin{table}[tb]
  \centering
  \small
  \begin{tabular}{rrrrrr}
    \toprule
    & \multicolumn{2}{c}{Size (wl)} & & \multicolumn{2}{c}{Precond.\ unknowns} \\
    \cmidrule(lr){2-3} \cmidrule(lr){5-6}
    $k$ & Plane & Nacelle & $N$ & Coarse & Fine \\
    \midrule
    20.8 & 207.9 & 20.8 & 5\,460\,500 & 31\,800 & 163\,400 \\
    23.4 & 233.8 & 23.4 & 6\,643\,800 & 36\,600 & 174\,100 \\
    28.6 & 285.8 & 28.6 & 9\,997\,300 & 48\,200 & 343\,200 \\
    30.2 & 301.8 & 30.2 & 11\,401\,300 & 49\,400 & 363\,600 \\
    34.2 & 341.8 & 34.2 & 15\,808\,800 & 50\,600 & 417\,600 \\
    37.2 & 371.8 & 37.2 & 18\,951\,300 & 50\,600 & 435\,600 \\
    37.8 & 377.7 & 37.8 & 19\,394\,500 & 50\,600 & 438\,000 \\
    40 & 399.7 & 40 & 20\,736\,600 & 92\,600 & 574\,800 \\
    40.4 & 403.7 & 40.4 & 20\,956\,800 & 109\,000 & 608\,000 \\
    44.4 & 443.7 & 44.4 & 23\,015\,700 & 140\,200 & 677\,700 \\
    44.6 & 445.7 & 44.6 & 23\,120\,300 & 140\,200 & 677\,700 \\
    47.2 & 471.7 & 47.2 & 26\,589\,700 & 143\,000 & 684\,900 \\
    48.8 & 487.7 & 48.8 & 27\,750\,200 & 145\,000 & 690\,500 \\
    \bottomrule
  \end{tabular}
  \caption{Aircraft with nacelles: size of the aircraft and of one nacelle in wavelengths, number of unknowns $N$ of the unpreconditioned discretization, and numbers of coarse and fine unknowns of the preconditioned block (one nacelle; the same block is used for both nacelles). The discretization used with $P_{\mathcal{T}}$, which is split in two stages on the nacelles, has 1--4\% fewer unknowns than $N$.}
  \label{tab:plane_sizes}
\end{table}

\begin{table}[tb]
  \centering
  \small
  \setlength{\tabcolsep}{4pt}
  \begin{tabular}{rrrrrrrr}
    \toprule
    & \multicolumn{4}{c}{GMRES iterations} & \multicolumn{3}{c}{Time (s)} \\
    \cmidrule(lr){2-5} \cmidrule(lr){6-8}
    $k$ & No nacelles & Unprec. & Prec. & Restart $50$ & Unprec.\ iter. & Prec.\ apply & Prec.\ setup \\
    \midrule
    20.8 & 28 & 378 & 56 & $>$1\,000 & 7.916 & 0.06942 & 11.97 \\
    23.4 & 29 & 274 & 33 & 347 & 12.35 & 0.07842 & 13.95 \\
    28.6 & 30 & 210 & 34 & 248 & 17.13 & 0.1169 & 27.75 \\
    30.2 & 30 & 411 & 35 & 663 & 19.55 & 0.1288 & 33.84 \\
    34.2 & 31 & 456 & 36 & 617 & 26.45 & 0.1251 & 31.57 \\
    37.2 & 31 & 298 & 36 & 860 & 28.56 & 0.1265 & 31.51 \\
    37.8 & 31 & 251 & 36 & 299 & 30.2 & 0.1264 & 31.48 \\
    40 & 32 & 426 & 37 & 587 & 31.6 & 0.2991 & 157.5 \\
    40.4 & 58 & 360 & 37 & 563 & 32.19 & 0.3898 & 245.9 \\
    44.4 & 32 & 276 & 37 & 353 & 47.12 & 0.5691 & 496.6 \\
    44.6 & 32 & 457 & 38 & $>$1\,000 & 46.22 & 0.5699 & 496.6 \\
    47.2 & 33 & 526 & 38 & $>$1\,000 & 51.62 & 0.6074 & 535.8 \\
    48.8 & 33 & 277 & 38 & 318 & 53.93 & 0.6028 & 553.9 \\
    \bottomrule
  \end{tabular}
  \caption{GMRES iterations for the aircraft without nacelles (unpreconditioned) and with nacelles: unpreconditioned, with the localized preconditioner $P_{\mathcal{T}}$ applied to the two nacelles, and unpreconditioned with restarts every 50 iterations ($>$1\,000: not converged within 1\,000 iterations). Times: average wall time per unpreconditioned GMRES iteration, average time per application of $P_{\mathcal{T}}$, and setup time of $P_{\mathcal{T}}$ (assembly and factorization of the coarse matrix), on 256 cores.}
  \label{tab:plane_timings}
\end{table}

\begin{table}[tb]
  \centering
  \small
  \begin{tabular}{rrrrrrr}
    \toprule
    & \multicolumn{3}{c}{Peak memory (GB)} & & \multicolumn{2}{c}{Krylov basis (GB)} \\
    \cmidrule(lr){2-4} \cmidrule(lr){6-7}
    $k$ & No nacelles & Unprec. & Prec. & Prec.\ matrix (GB) & Unprec. & Prec. \\
    \midrule
    20.8 & 55.71 & 88.61 & 73.3 & 7.534 & 30.76 & 4.501 \\
    23.4 & 68.9 & 96.91 & 87.6 & 9.98 & 27.13 & 3.242 \\
    28.6 & 99.33 & 128.6 & 132 & 17.31 & 31.28 & 4.888 \\
    30.2 & 103.9 & 165.7 & 161 & 18.18 & 69.83 & 5.744 \\
    34.2 & 127.3 & 228.9 & 184.6 & 19.08 & 107.4 & 8.201 \\
    37.2 & 134.2 & 219.5 & 196.8 & 19.08 & 84.15 & 9.833 \\
    37.8 & 136.3 & 209.3 & 198.5 & 19.08 & 72.54 & 10.07 \\
    40 & 142 & 272.8 & 225.5 & 63.89 & 131.6 & 11.22 \\
    40.4 & 148.2 & 256 & 250.9 & 88.52 & 112.4 & 11.37 \\
    44.4 & 176.7 & 269.2 & 347.9 & 146.4 & 94.66 & 12.57 \\
    44.6 & 177.4 & 335.9 & 348.7 & 146.4 & 157.4 & 12.97 \\
    47.2 & 305.1 & 415.3 & 448.2 & 152.4 & 208.4 & 14.94 \\
    48.8 & 310.4 & 370.6 & 455.1 & 156.6 & 114.5 & 15.59 \\
    \bottomrule
  \end{tabular}
  \caption{Memory for the three full-GMRES solves of Table~\ref{tab:plane_timings}. Peak memory: private memory summed over the 256 MPI ranks, taking the larger of the setup and solve peaks (an upper bound on the simultaneous peak, since the ranks need not peak at the same time). Prec.\ matrix: size of the coarse matrix of $P_{\mathcal{T}}$, stored in single precision. Krylov basis: $N\times(\text{iterations})$ double-precision complex vectors.}
  \label{tab:plane_memory}
\end{table}

The iteration counts and timings in Table~\ref{tab:plane_timings} show that the
nacelles alone are responsible for the large iteration counts. Without them,
unrestarted GMRES requires 28--33 iterations at all but one wavenumber; with
them, it requires 210--526. The latter count varies irregularly with $k$, as is
typical of trapping geometries near resonance. Restarted GMRES does not converge
within 1000 iterations at three of the thirteen wavenumbers, and at the
remaining ten it requires 1.2 to 2.9 times as many iterations as unrestarted
GMRES. With the localized preconditioner, the iteration count is 33-38,
which is within a few iterations of the count for the aircraft without nacelles
at every wavenumber except $k=20.8$. At that wavenumber, which is most likely
close to a resonance, the preconditioned count of 56 is twice the no-nacelle
count of 28, but it is still far smaller than the 378 iterations required
without the preconditioner.

The additional cost of the preconditioner is small. Each application of
$P_{\mathcal{T}}$ takes at most 1.2\% of the time of an unpreconditioned
iteration, and its setup takes no longer than about 11 such iterations. At
$k=47.2$, for example, the complete preconditioned solve takes about 0.7~h,
compared with 7.5~h for unrestarted GMRES, a speedup of roughly a factor of ten.

These time savings do come at the expense of a mild memory cost. Table~\ref{tab:plane_memory} reports the memory usage of the preconditioned solve, which is governed by two opposing effects: the coarse matrix adds memory, whereas the reduced iteration count saves memory by shrinking the Krylov basis. Despite the somewhat steep memory cost of the preconditioner, the preconditioned solve often uses comparable and sometimes less memory than the unpreconditioned solve, whose large iteration counts require large Krylov subspaces. Although restarting can reduce the unpreconditioned memory cost, Table~\ref{tab:plane_timings} shows that it significantly increases the computational cost.

\subsection{Time-domain evaluation}\label{sec:num_time}
% DRAFT (Claude, 2026-12-09). Numbers from the FTH-SS K50 run of ThreeDResonances/FTHSS_3D/drivers/fthss_plane.cpp:
% frequency chunks SLURM jobs 16575--16582 (2 nodes / 256 ranks each), time-domain job 16724 (4 nodes / 512 ranks).
% Logs /scratch/msantana/k50_*.out; output /scratch/msantana/ThreeD_TimeDomain/fthss_plane_k50{.h5,_viz.h5,_viz.xdmf}.
% Field peak statistics: /scratch/msantana/fasteval_debug/k50_peak_stats.txt.
% K15 run (2026-12-10): frequency chunks SLURM jobs 16863--16866 (1 node / 128 ranks each), time-domain job 16867
% (2 nodes / 256 ranks). Logs /scratch/msantana/k15_*.out; output /scratch/msantana/ThreeD_TimeDomain/fthss_plane_k15*.
% Nacelle ring-down statistics: /scratch/msantana/fasteval_debug/k15_nacelle_scale/scale_report.txt (directory since removed).
% Figure fig:plane_k15: /scratch/msantana/Plane_Logs/compose_grid_r3.py frames (panels from render_grid_panels.py,
% field u_tot_real of fthss_plane_k15_viz.h5, in /scratch/msantana/Plane_Grid_Round3/).

% Version 2: For the very large plane we need some evidence that the singularity subtraction worked.

As a final application of the preconditioner we compute the time-domain field scattered by the aircraft of Section~\ref{sec:num_partial} using the singularity subtraction enabled Frequency-Time-Hybrid Method (FTH-SS) method~\cite{bruno2026fthss}. In doing so we demonstrate the slow decay in time of the wavefield which is characteristic of trapping obstacles.

In Section~\ref{sec:fthss} we briefly summarize the FTH-SS method for specific case of Gaussian pulses used here, and refer to~\cite{bruno2026fthss, abl} for details. Then in Section~\ref{sec:td_low_freq} we then consider a wide-band pulse, $\ome\in[12,15]$, for which the field is computed on a plane through the aircraft and its nacelles over a long time interval, and, more briefly, in Section~\ref{sec:td_high_freq} a narrow-band pulse at high frequency, $\ome\in[49.5,50]$.

\subsubsection{The FTH-SS method}\label{sec:fthss} In the time domain, the scattered field $u(x,t)$ satisfies the wave equation
\begin{subequations}\label{eq:wave}
  \begin{align}
    \frac{\partial^2 u}{\partial t^2}(x,t) - \Delta u(x,t) &= 0, && x\in\R^3\setminus\overline{\Omega},\ t>0,\\
    u(x,0) = \frac{\partial u}{\partial t}(x,0) &= 0, && x\in\R^3\setminus\overline{\Omega},\\
    u(x,t) &= b(x,t), && (x,t)\in\Gamma\times[0,T^{\mathrm{inc}}],\label{eq:wavebnd}
  \end{align}
\end{subequations}
with unit wave speed, so that the corresponding time-harmonic problems are given by~\eqref{eq:helmholtz} with $k=\ome$, and with sound-soft boundary data $b(x,t)=-u^i(x,t)$ given by an incident field $u^i$. Here $u^i$ is a plane-wave pulse $u^i(x,t)=a(t-t_0-\bp\cdot x)$ with direction $\bp$ and delay $t_0$, chosen so that $u^i$ is negligible on $\Gamma$ at $t=0$, whose time profile
\begin{equation}\label{eq:pulse}
a(t)=\frac{1}{2\pi}\int_{-\infty}^{\infty}B(\ome)e^{-\ii\ome t}\,d\ome,\qquad B(\ome)=e^{-(\ome-\ome_0)^2/\sigma^2},
\end{equation}
has a Gaussian spectrum centered at $\ome_0$. The width $\sigma^2$ is chosen so that $B(\ome)$ is negligible up to some tolerance $\varepsilon_{inc}$ outside a frequency interval $[W_1,W_2]$. The solution of~\eqref{eq:wave} is then approximated by the Fourier transform
\begin{equation}\label{eq:fourier_synth}
u(x,t)\approx \frac{1}{2\pi}\int_{W_1}^{W_2}B(\ome)\,U(x,\ome)\,e^{-\ii\ome(t-t_0)}\,d\ome,
\end{equation}
where $U(x,\ome)$ is the field scattered at wavenumber $k=\ome$ by the plane wave $e^{\ii\ome\bp\cdot x}$, which is obtained by solving~\eqref{eq:cfie} and evaluating~\eqref{eq:cfie_rep} using the high frequency quadrature rules presented in~\cite{abl}. For trapping obstacles, $U(x,\cdot)$ has scattering poles $\rho_n$ just below the real axis. Near them it varies rapidly, so a direct quadrature of~\eqref{eq:fourier_synth} requires a very fine frequency grid, and the corresponding time-domain field decays slowly, as $e^{\operatorname{Im}(\rho_n)t}$. The FTH-SS method removes these singularities explicitly. From the densities computed at $M$ equispaced frequencies $\ome_j\in[W_1,W_2]$, the poles $\rho_n$ in the box 
\begin{equation}\label{eqn:pole_box}
    \mathcal{B}(W_1,W_2,h) \coloneq \{W_1<\operatorname{Re}\rho<W_2,\ -h<\operatorname{Im}\rho<0\}
\end{equation}
 are obtained by vector AAA approximation~\cite{guttel2024randomized} of randomly sketched densities, as in Section~\ref{sec:num_eigen} and~\cite{bruno2026fthss}. The barycentric form of the approximation then gives the residues of the density, and evaluating~\eqref{eq:cfie_rep} at $k=\rho_n$ with these residues gives the residues $d_n(x)$ of the field. Writing $U(x,\ome)=U_s(x,\ome)+\sum_n d_n(x)/(\ome-\rho_n)$, the scattered field becomes
\begin{equation}\label{eq:fthss}
u(x,t)\approx\frac{1}{2\pi}\int_{W_1}^{W_2}B(\ome)\,U_s(x,\ome)\,e^{-\ii\ome(t-t_0)}\,d\ome+\sum_n d_n(x)\,E_n(t-t_0),\qquad E_n(\tau)=\frac{1}{2\pi}\int_{W_1}^{W_2}\frac{B(\ome)e^{-\ii\ome\tau}}{\ome-\rho_n}\,d\ome.
\end{equation}
The first term has a smooth integrand and is computed by quadrature from the samples $U_s(x,\ome_j)$. The functions $E_n$ do not depend on $x$; they are computed by quadrature for moderate times and, beyond a threshold time specified in~\cite{bruno2026fthss}, by the asymptotic expression $E_n(\tau)\approx-\ii B(\rho_n)e^{-\ii\rho_n\tau}$, which captures the slowly decaying resonant ring-down. All linear solves therefore occur in the $M$ frequency-domain problems, which are independent of each other: the residues require only evaluations of~\eqref{eq:cfie_rep}. The field produced by the real incident pulse $2\operatorname{Re}u^i$ is $2\operatorname{Re}u$.

\subsubsection{Long-time ring-down of the aircraft nacelles}\label{sec:td_low_freq}
We consider the aircraft of Section~\ref{sec:num_partial} illuminated by a pulse with $[W_1,W_2]=[12,15]$, over which the aircraft is between 120 and 150 wavelengths long, with $\ome_0=13.5$ and $\sigma=0.244$, so that $B\le10^{-4}$ outside the interval. The incidence direction is $\bp\approx(0.775,0.447,0.447)$, which is tilted $30^\circ$ from the axis of the fuselage toward each of the $y$ and $z$ axes, as in Section~\ref{sec:num_partial}. Equation~\eqref{eq:cfie} is solved at $M=200$ equispaced frequencies $\ome_j=12+0.015j$, $j=0,\dots,199$, with the discretization and localized preconditioner of Section~\ref{sec:num_partial} ($2\,779\,500$ unknowns at $W_2=15$; at these frequencies the coarse grid of each nacelle consists of its 134 original patches, giving $13\,400$ coarse and $93\,200$ fine unknowns per nacelle). The IFGF interpolation orders are $(P_s,P_{\mathrm{ang}})=(3,5)$, GMRES is run to a relative residual of $10^{-5}$, and a new preconditioner is built at each frequency. The field is evaluated by the IFGF method, with a near-surface correction, on the horizontal plane $z=-2.4$ through the axes of both nacelles, over $[-4,66]\times[-32,32]$ with spacing $0.04$ (about 10 points per wavelength at $\ome=15$; $1751\times1601=2\,803\,351$ targets, of which the $91\,144$ inside the aircraft are discarded). The time-domain field is computed at $5\,684$ times in $[0,227.3]$ ($\Delta t\approx0.04$, about 12 samples per period at $\ome_0$), which covers the passage of the pulse over the aircraft followed by approximately 160 time units of ring-down in the nacelles.

The 200 frequencies were split into four groups of 50 consecutive frequencies, which were solved as independent jobs on one node each. Every node has two 64-core AMD EPYC 9534 processors, i.e.\ 128 physical cores, and 1.5\,TB of memory, and one MPI rank was run per physical core. The densities and the fields at the targets were stored, and a single subsequent job on two nodes computed the poles, the residues and the time-domain field. Preconditioned GMRES required between 36 and 39 iterations, with a mean of 37.9, and each frequency took 348\,s on average on one node, including 10\,s for the evaluation of the field at the targets. The AAA approximation of the densities sketched with 20 random vectors converged to a relative error of $9.9\times10^{-4}$ with 49 poles in the box $\mathcal{B}(W_1,W_2,h)$~\eqref{eqn:pole_box} with $h=0.1$. The imaginary parts of the poles ranged from between $-0.0997$ and $-1.3\times10^{-4}$. Table~\ref{tab:fthss_cost} lists the cost of each part of the computation: the whole computation took 22.1 node-hours, of which 88\% were spent in the frequency-domain solves. Nearly all of the remainder is the computation of the field residues, where each pole requires a discretization of~\eqref{eq:cfie_rep} at the complex wavenumber $\rho_n$ and an evaluation at the targets, but no linear solve.

\begin{table}[tb]
  \centering
  \small
  \begin{tabular}{lrrrrrr}
    \toprule
    & \multicolumn{3}{c}{$\ome\in[12,15]$, $M=200$} & \multicolumn{3}{c}{$\ome\in[49.5,50]$, $M=100$} \\
    \cmidrule(lr){2-4}\cmidrule(lr){5-7}
    Part & Nodes & Wall time & Node-h & Nodes & Wall time & Node-h \\
    \midrule
    Frequency-domain solves & $4\times1$ & 4.7--5.0\,h & 19.4 & $8\times2$ & 13.9--15.5\,h & 237.4 \\
    Setup and loading of the frequency data & 2 & 1.8\,min & 0.06 & 4 & 9.2\,min & 0.6 \\
    AAA approximation and density residues & 2 & 1.4\,s & $<0.01$ & 4 & 1.2\,s & $<0.01$ \\
    Field residues at the poles & 2 & 1.2\,h & 2.4 & 4 & 4.5\,h & 18.0 \\
    Time-domain synthesis and output & 2 & 5.3\,min & 0.2 & 4 & 14\,min & 0.9 \\
    \midrule
    Total & & & 22.1 & & & 257.0 \\
    \bottomrule
  \end{tabular}
  \caption{Cost of the two FTH-SS computations for the aircraft. The frequency-domain solves were run as independent jobs ($4\times1$: four jobs on one node each; $8\times2$: eight jobs on two nodes each), and their wall time is per job. Each node has 128 physical cores (two AMD EPYC 9534 processors), with one MPI rank per core.}
  \label{tab:fthss_cost}
\end{table}

\begin{figure}[tb]
  \centering
  \includegraphics[width=\textwidth]{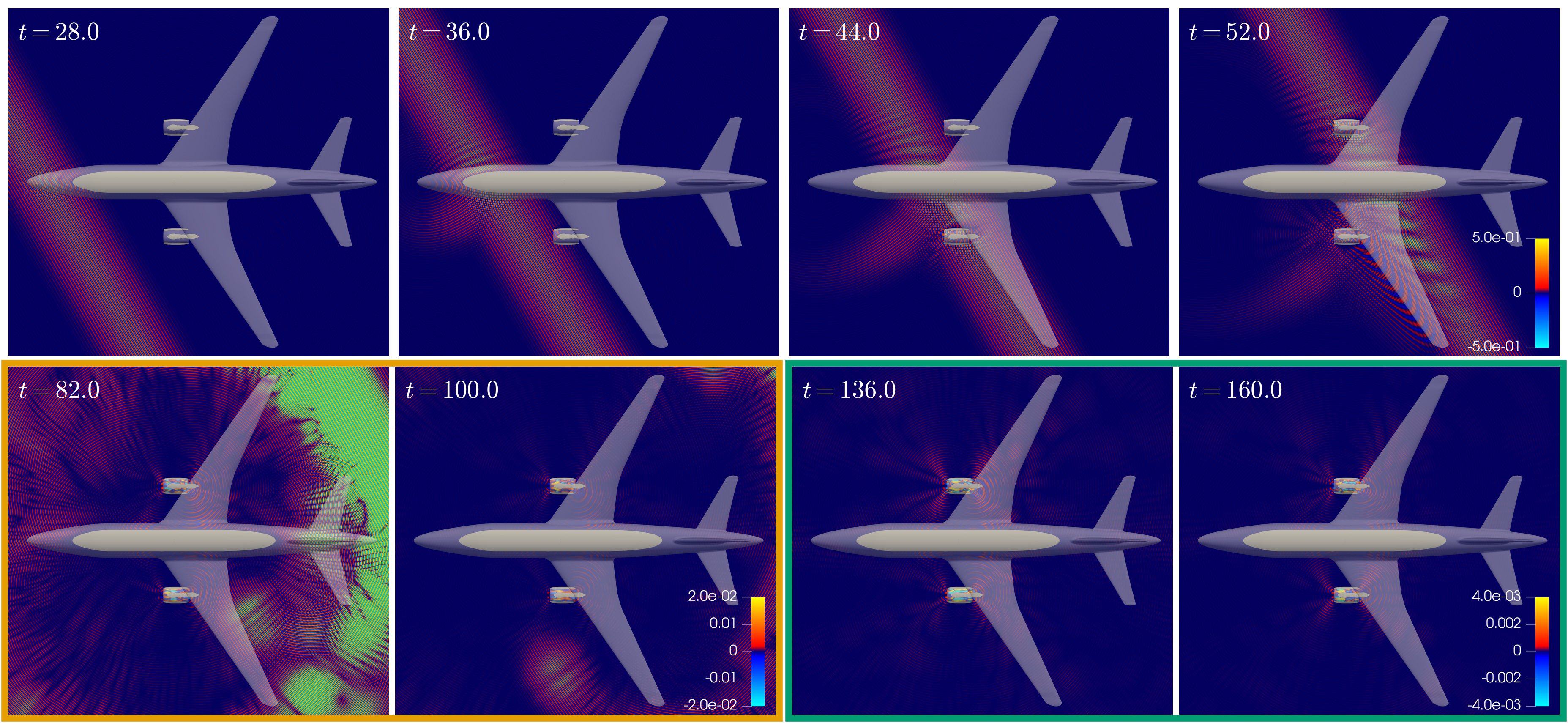}
  \caption{Total field $2\operatorname{Re}u_{\mathrm{tot}}$, $u_{\mathrm{tot}}=u^i+u$, on the plane $z=-2.4$ through the axes of the nacelles, for the pulse with $\ome\in[12,15]$; the aircraft is rendered semi-transparent. Top row: passage of the pulse over the aircraft, $t=28$, 36, 44 and 52, color scale $[-0.5,0.5]$. Bottom row, orange frame: $t=82$ and 100, color scale $[-0.02,0.02]$. Bottom row, green frame: $t=136$ and 160, color scale $[-0.004,0.004]$. The different color scales correspond to different time windows, in each of which a different set of modes dominates the field.}
  \label{fig:plane_k15}
\end{figure}

Figure~\ref{fig:plane_k15} shows the total field $2\operatorname{Re}u_{\mathrm{tot}}$, with $u_{\mathrm{tot}}=u^i+u$, on the plane at eight times. During the passage of the pulse (top row), the field reaches $|2\operatorname{Re}u_{\mathrm{tot}}|=1.01$, about $3.6$ times the amplitude $0.279$ of the incident pulse, and values of up to $0.7$ inside the nacelles. The pulse has passed the nacelles by $t\approx60$--$68$, and the remaining field is shown in the bottom row with color scales $25$ and $125$ times finer than in the top row. The different color scales correspond to different modes dominating the field. At $t=82$ and $100$ (orange frame) the field is still dominated by the faster-decaying modes associated with the aircraft as a whole, and the field scattered by the wings, fuselage and tail is still visible at $t=82$. By $t=136$ and $160$ (green frame) these modes have decayed, and the field outside the nacelles consists almost entirely of the radiation leaking out of their inlets, which is produced by the slowly decaying modes trapped in the nacelles.

Inside the nacelles, the field decays rapidly after the passage of the pulse, to about $0.04$ at $t=100$, but then only slowly, to about $0.03$ at the end of the computed interval, $t=227.3$, i.e.\ more than 160 time units after the pulse has passed. This slow decay is consistent with the pole $14.2905-1.3\times10^{-4}\ii$, closest to the real axis, whose decay time $1/|\operatorname{Im}\rho_n|$ is about $7\,400$. A direct quadrature of~\eqref{eq:fourier_synth} would have to resolve this pole, at a distance $1.3\times10^{-4}$ from the real axis, and would therefore require a frequency spacing much smaller than $10^{-4}$, i.e.\ tens of thousands of frequency-domain solves over the interval rather than the two-hundred solves used here.

\subsubsection{High-Frequency Time-Domain Scattering}\label{sec:td_high_freq} The same computation was carried out for the frequency interval $[W_1,W_2]=[49.5,50]$, over which the aircraft is approximately 500 wavelengths long, with $\ome_0=49.75$ and $\sigma^2=6.79\times10^{-3}$. Equation~\eqref{eq:cfie} was solved at $M=100$ equispaced frequencies $\ome_j=49.5+0.005j$, with $28\,753\,000$ unknowns ($160\,600$ coarse and $721\,700$ fine unknowns per nacelle), in eight independent jobs on two nodes each. Preconditioned GMRES required between 49 and 74 iterations, with a mean of 51.3; counts above 60 occurred only at four frequencies in $[49.885,49.915]$, next to the poles $49.8891-0.0019\ii$ and $49.8842-0.0018\ii$. Each frequency took 4\,250\,s on average on two nodes, and the AAA approximation yielded 42 poles in the box with $h=0.1$. The field was computed on the same plane with spacing $0.02$ ($11.2$ million targets) for $t\in[0,289.4]$; the cost of the computation, 257 node-hours, is broken down in Table~\ref{tab:fthss_cost}.

\begin{figure}[tb]
  \centering
  \includegraphics[width=\textwidth]{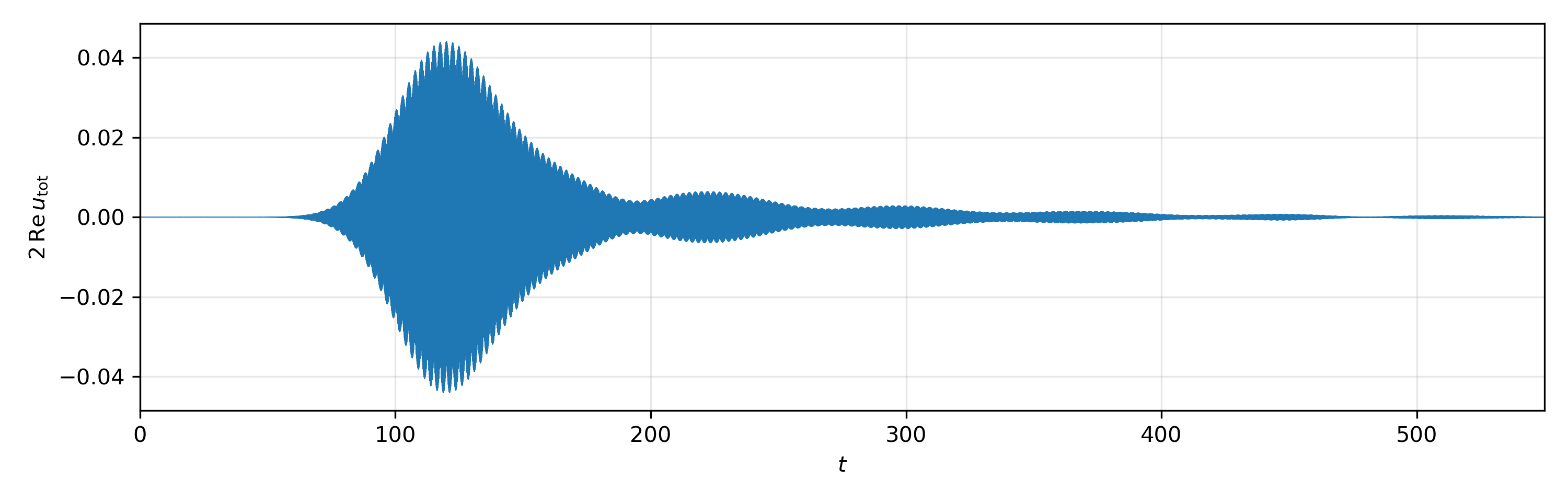}
  \caption{Total field $2\operatorname{Re}u_{\mathrm{tot}}$ at the point $(27,10.74,-2.4)$ inside a nacelle duct, for the aircraft illuminated by the pulse with $\ome\in[49.5,50]$. After the passage of the pulse ($t\approx120$), the field trapped in the nacelle decays slowly.}
  \label{fig:nacelle_trace}
\end{figure}

% Figure: /scratch/msantana/fasteval_debug/nacelle_trace/ (long_trace.cpp evaluates eq:fthss at one target from the
% stored /sing_sub/Us and /sing_sub/residues; plot_paper.py). Agrees with the full-plane run for t <= 289.4 to 2e-9.
For this pulse, Figure~\ref{fig:nacelle_trace} shows the long-time behavior of the total field $2\operatorname{Re}u_{\mathrm{tot}}$ at the point $(27,10.74,-2.4)$ inside the duct of one of the nacelles, between the cowling and the engine core. Since the samples $U_s(x,\ome_j)$ and the residues $d_n(x)$ are stored, \eqref{eq:fthss} can be evaluated at any point and any later time at negligible cost, and the trace is shown up to $t=550$, well beyond the interval used on the full plane. The field reaches a maximum of $0.044$ at $t\approx120$, comparable to the amplitude $0.046$ of the incident pulse, and then decays slowly through a sequence of beats, produced by the interference of the resonances associated with the poles closest to the real axis, to about $4\times10^{-4}$ for $t\in[500,550]$. The switch from quadrature to the asymptotic expression for $E_n$, which takes place at $t\approx282.5$ for this pulse, causes no visible discontinuity.

\FloatBarrier
%=====================================================================
\section{Conclusions}\label{sec:conclusions}
This paper introduced a novel preconditioner for integral equations based on the
inversion of a coarsely discretized integral equation operator. Numerical experiments demonstrated that it
drastically reduces iteration counts for trapping obstacles, even in challenging
settings such as random incident fields, near-resonant frequencies, and complex
frequencies. The setup typically takes no longer than about ten unpreconditioned
iterations, and the cost of each application is negligible, so the total time
required to solve trapping scattering problems is greatly reduced. Applications
to scattering-pole computation, time-domain evaluation, and high-accuracy
simulation illustrated the robustness of the preconditioner over a range of
geometries and frequencies. A promising direction for future work is to explore whether fast direct
solvers~\cite{martinsson2019fast,hackbusch2015hierarchical} could reduce the time and memory costs of the
most expensive part of the method, namely, the LU factorization of the
coarse-grid matrix.

%=====================================================================
\section{Acknowledgments}
The authors gratefully acknowledge support from NSF
Graduate Research Fellowship No. 2139433.

\section{Statement of AI use}\label{sec:ai}
AI was used in the drafting, revision, and editing of the manuscript. AI tools were additionally used to assist in coding. The authors accept full responsibility for both the code and the manuscript

\bibliographystyle{unsrt}
\bibliography{references}

\end{document}